\documentclass[11pt,a4paper]{amsart}
\usepackage{iftex}
\ifPDFTeX
  \usepackage[T1]{fontenc}
  \usepackage[utf8]{inputenc}
\fi
\usepackage{lmodern}
\usepackage[hmargin=33mm,vmargin=30mm]{geometry}
\usepackage{microtype}
\usepackage{amssymb,mathtools}
\usepackage{booktabs,tabularx,enumitem}
\usepackage[hidelinks,unicode]{hyperref}
\hypersetup{pdftitle={The Calder\'on problem with random conductivities: Lipschitz stability with high probability},pdfauthor={Luca Finotti, Matteo Santacesaria}}
\numberwithin{equation}{section}
\newtheorem{theorem}{Theorem}[section]
\newtheorem{lemma}[theorem]{Lemma}
\newtheorem{proposition}[theorem]{Proposition}
\newtheorem{corollary}[theorem]{Corollary}
\theoremstyle{definition}
\newtheorem{definition}[theorem]{Definition}
\newtheorem{example}[theorem]{Example}
\theoremstyle{remark}
\newtheorem{remark}[theorem]{Remark}
\setlist[enumerate,1]{leftmargin=*,label=(\alph*),itemsep=2pt}
\setlist[itemize,1]{leftmargin=*,itemsep=3pt}
\begin{document}

\title[The Calder\'on problem with random conductivities]{The Calder\'on problem with random conductivities:\\Lipschitz stability with high probability}

\author{Luca Finotti}
\address{MaLGa Center, Department of Mathematics, University of Genoa, Italy}
\email{luca.finotti@edu.unige.it}

\author{Matteo Santacesaria}
\address{MaLGa Center, Department of Mathematics, University of Genoa, Italy}
\email{matteo.santacesaria@unige.it}

\date{}


\begin{abstract}
Calder\'on's inverse conductivity problem is severely ill-posed: under any finite number of smoothness assumptions, the inverse map is only logarithmically stable, and this is optimal. We ask whether this instability is typical when the conductivity is drawn at random from a population, that is, whether one can discard an exceptional set of small probability outside of which the inverse map is Lipschitz. To exclude trivial answers, the population is required to have full support on the a priori class and no atoms. We construct such a population on a Sobolev class of conductivities in dimension $d\ge3$: for every $\eta\in(0,1)$, the inverse map is Lipschitz in $L^\infty$ on a compact set of probability at least $1-\eta$, with constant polynomial in $1/\eta$, whereas its $L^\infty$ modulus of continuity remains logarithmic on every set of full probability. The choice of the population is critical: if the log-conductivity is Gaussian, conditioned on the same Sobolev class, every Lipschitz-stable set has probability zero. In dimension $d=2$, the same construction applies to bounded measurable conductivities, for which the inverse map is discontinuous in $L^2$ on every set of full probability, and yet Lipschitz in $L^2$, and even in $L^\infty$, with high probability. A diagonal model exhibits the same dependence on the population. Finally, for general forward maps on Polish spaces, we characterize the populations that are stable with high probability, and when such a population with full support and no atoms exists. We also give an example of a compact linear forward map for which the best H\"older exponent attainable with high probability is $1/2$.
\end{abstract}

\maketitle

\section{Introduction}

An inverse problem consists in recovering an unknown quantity $x\in X$ from indirect data $F(x)\in Y$, where the forward map $F:X\to Y$ is known and, in most problems of interest for partial differential equations, nonlinear. Even when $F$ is injective, the inverse map can be extremely sensitive to perturbations of the data. This sensitivity is measured by the modulus of continuity of $F^{-1}$ on an a priori class $K\subseteq X$ of admissible unknowns,
\begin{equation}\label{eq:intro-modulus}
 \omega_K(t)=\sup\bigl\{d_X(x_1,x_2):x_1,x_2\in K,\ d_Y(F(x_1),F(x_2))\le t\bigr\},\qquad t\ge0,
\end{equation}
where $d_X$ and $d_Y$ are the metrics on $X$ and $Y$. If $K$ is compact and $F$ is continuous and injective on $K$, then $\omega_K(t)\to0$ as $t\to0$ \cite{TikhonovArsenin1977}, and the decay of $\omega_K$ near zero (Lipschitz, H\"older, or logarithmic) governs noise propagation, regularization rates \cite{EnglHankeNeubauer1996,Isakov2017}, and the convergence of iterative reconstruction schemes \cite{DeHoopQiuScherzer2012}. We say that $\omega_K$ is logarithmic if, for small $t$, it is bounded from above and from below by negative powers of $\log(1/t)$.

Our motivating problem is Calder\'on's inverse conductivity problem \cite{Calderon1980}, the mathematical model of electrical impedance tomography \cite{Borcea2002,MuellerSiltanen2012}. On a bounded smooth domain $\Omega\subset\mathbb R^d$, the Dirichlet-to-Neumann map $\Lambda_\gamma:H^{1/2}(\partial\Omega)\to H^{-1/2}(\partial\Omega)$ sends a boundary voltage $f$ to the boundary current $\gamma\partial_\nu u|_{\partial\Omega}$, where $\nu$ is the outward unit normal and $u$ solves $\operatorname{div}(\gamma\nabla u)=0$ in $\Omega$ with $u=f$ on $\partial\Omega$. The problem is to recover the conductivity $\gamma$ from $\Lambda_\gamma$. Under any finite number of smoothness assumptions on $\gamma$, the inverse map $\Lambda_\gamma\mapsto\gamma$ is only logarithmically stable \cite{Alessandrini1988}, and Mandache \cite{Mandache2001} proved that this severe instability is optimal.

A logarithmic modulus accounts for every pair of unknowns in $K$, however unlikely. In this paper we equip the a priori class $K$ with a Borel probability measure $\mu$, which we call a \emph{population} (a prior, in Bayesian terminology), and ask how much of the instability survives when the unknown is drawn at random from $\mu$. Once a single unknown $x\in K$ is drawn from $\mu$, it is fixed and deterministic, its data $F(x)$ are exact, and the goal is to recover $x$ itself rather than the statistics of a random medium. Given a failure probability $\eta\in(0,1)$, we measure the best stability achievable outside an exceptional set of probability at most $\eta$,
\[
 \omega_{\mu,\eta}(t)=\inf\bigl\{\omega_A(t):A\subseteq K\text{ Borel},\ \mu(A)\ge1-\eta\bigr\},
\]
where $\omega_A$ is defined as in \eqref{eq:intro-modulus} with $K$ replaced by $A$. Our central question is the following.
\begin{quote}\itshape
\textup{\textbf{(Q)}} If the inverse problem is only logarithmically stable on $K$, can the instability be confined to a set of small probability? That is, does there exist a probability measure $\mu$ on $K$ such that, for every $\eta>0$, the inverse map is Lipschitz on a set of probability at least $1-\eta$?
\end{quote}
Note that a single set is required for each $\eta$; this is more than a linear bound on $\omega_{\mu,\eta}(t)$, where the set may change with $t$ (Section~\ref{sec:framework}).

Two restrictions on $\mu$ are essential to rule out trivial answers. First, $\mu$ must have \emph{full support} on $K$, that is, it must give positive probability to every nonempty relatively open subset of $K$; otherwise we would merely be restricting the problem deterministically to a smaller class. Second, $\mu$ must have \emph{no atoms}, that is, no single unknown may have positive probability; otherwise $\mu$ could place mass $1-\eta$ on a finite set, on which distinct points have distinct data and the inverse is automatically Lipschitz. We call such a law \emph{admissible}. Moreover, for any law with full support, discarding a set of probability zero cannot improve the optimal constant of a stability estimate of any given type (Lemma~\ref{lem:22}). Any gain in stability therefore requires discarding a set of positive, though arbitrarily small, probability.

\subsection{Main results}

We show that the answer to question~(Q) can be positive for Calder\'on's problem, explain the mechanism behind this phenomenon, and identify its limitations.

\emph{Smooth conductivities in dimension $d\ge3$.}
Let $d\ge3$, let $D\Subset\Omega$ be a nonempty open subset, and fix $s>d/2+2$ and $r>0$. Consider the Sobolev class $\Gamma_r=\{e^{2u}:u\in H^s_0(D),\ \|u\|_{H^s}\le r\}$, equipped with the $L^\infty(\Omega)$ distance, and measure data errors in the operator norm $\|\cdot\|_*$ of $\mathcal L(H^{1/2}(\partial\Omega),H^{-1/2}(\partial\Omega))$. Our main PDE result (Theorem~\ref{thm:25}) can be stated informally as follows:
\begin{quote}
\emph{For every $\kappa>0$, there exist an admissible probability measure $\mu$ on $\Gamma_r$, concentrated on $C^\infty$ conductivities, and a constant $C_0>0$ such that for every $\eta\in(0,1)$ there is a compact nowhere dense set $A_\eta\subseteq\Gamma_r$ with $\mu(A_\eta)\ge1-\eta$ and}
\[
 \|\gamma_1-\gamma_2\|_{L^\infty(\Omega)}\le C_0\eta^{-\kappa}\|\Lambda_{\gamma_1}-\Lambda_{\gamma_2}\|_*,\qquad \gamma_1,\gamma_2\in A_\eta.
\]
\emph{On every Borel set $A\subseteq\Gamma_r$ of full probability under any full-support law, the modulus $\omega_A(t)$ still satisfies logarithmic upper and lower bounds as $t\downarrow0$.}
\end{quote}
Thus the logarithmic instability disappears once a set of arbitrarily small probability is discarded. We call the growth of the Lipschitz constant as $\eta\to0$ the \emph{confidence cost}; here it is polynomial in $1/\eta$.

The measure $\mu$ is a \emph{randomly truncated sieve prior} \cite{ArbelGayraudRousseau2013,GemanHwang1982,Grenander1981,Ray2013}; the name refers to Grenander's method of sieves, which approximates an infinite-dimensional parameter space by an increasing sequence of finite-dimensional sets. One draws a random dimension $M$ and samples $u$ uniformly from the radius-$r$ ball in the span of the first $M$ smooth basis functions of $H^s_0(D)$. Every draw thus lies in a finite-dimensional set, on which the inverse map is Lipschitz \cite{AlbertiSantacesaria2019} with a constant that blows up with the dimension; calibrating the tail of $M$ to these constants yields the confidence cost $C_0\eta^{-\kappa}$. This law is designed to exhibit the phenomenon rather than to model physical conductivities. The choice of the population is essential: a centred Gaussian log-conductivity in $H^s_0(D)$, conditioned on the same Sobolev ball, gives probability zero to every Borel set on which the inverse is Lipschitz, even when the error is measured in the weaker $L^2(\Omega)$ norm (Proposition~\ref{prop:gauss-pde}). In fact, every such set is nowhere dense in $\Gamma_r$ (Remark~\ref{rem:nowhere-dense}), so the exceptional sets $\Gamma_r\setminus A_\eta$ are open and dense.

\emph{Bounded measurable conductivities in dimension two.}
The same mechanism applies even without smoothness, where the inverse map has no modulus of continuity at all. In dimension $d=2$, consider the noncompact class $\mathcal A_\lambda(D)$ of bounded measurable conductivities taking values in $[\lambda^{-1},\lambda]$ on an open square $D\Subset\Omega$ and $1$ outside $D$, equipped with the $L^2(\Omega)$ distance (Theorem~\ref{thm:calderon-linfty}). Although $\gamma\mapsto\Lambda_\gamma$ is continuous (by Meyers' regularity) and globally injective \cite{AstalaPaivarinta2006}, interior translations of finely oscillating conductivities make the inverse discontinuous on every nonempty relatively $L^2$-open set and on every full-probability set. Yet a calibrated sieve prior on piecewise constant conductivities on nested dyadic grids in $D$ is admissible on $(\mathcal A_\lambda(D),L^2(\Omega))$ and achieves Lipschitz stability in $L^2$, and even in $L^\infty$, with constants of order $\eta^{-\kappa}$ on compact nowhere dense sets of probability at least $1-\eta$. Remark~\ref{rem:calderon-linfty-3d} records that every step except global uniqueness on $\mathcal A_\lambda(D)$ extends verbatim to $d\ge3$.

\emph{Model problems and general theory.}
Beyond the Calder\'on problem, we develop a general framework and test it on sharp model problems:
\begin{itemize}
\item \emph{A linear diagonal model (Section~\ref{sec:diagonal}).} 
For a diagonal operator $T_\alpha$ on $\ell^2$ with singular values $e^{-\alpha j}$, the modulus of continuity of the inverse is logarithmic on every nonempty relatively open subset of a compact Sobolev ellipsoid $E_s$. Nevertheless, a sieve prior of random dimension on $E_s$ is Lipschitz stable with high probability: for every $\eta\in(0,1)$ the inverse is Lipschitz on a set of probability at least $1-\eta$, and we compute the optimal constant exactly; it grows polynomially in $1/\eta$ (Theorem~\ref{thm:24}).
Lipschitz stability with high probability thus depends on the structure of the population rather than on nonlinearity of the forward map.
\item \emph{Structure and existence (Sections~\ref{sec:necessity}--\ref{sec:existence}).} On any Polish space $K$, fix a rate function $\varphi$, which prescribes the form $d_X\le L\,\varphi(d_Y)$ of the stability estimate (e.g.\ $\varphi(t)=t$ for Lipschitz stability); a set on which such an estimate holds is called $\varphi$-stable. A probability measure $\mu$ gives probability arbitrarily close to one to $\varphi$-stable sets if and only if it is concentrated on an increasing sequence of compact $\varphi$-stable sets, equivalently a mixture of laws concentrated on nested stable sets (Theorem~\ref{thm:31}). Moreover, $K$ carries an admissible law with this property if and only if every nonempty relatively open subset of $K$ contains an uncountable $\varphi$-stable set, in which case the confidence cost can be bounded above, up to a constant, by any prescribed function diverging as $\eta\downarrow0$ (Theorem~\ref{thm:32}).
\item \emph{H\"older without Lipschitz stability (Section~\ref{sec:pulses}).} On a compact class of rescaled indicator functions of intervals in $L^2(0,1)$, with a linear forward map and a logarithmic modulus, every population is H\"older stable with exponent $1/2$ with high probability, whereas every H\"older-stable set with exponent $\theta>1/2$ is countable, hence null for every atomless law (Proposition~\ref{prop:pulses}); in $L^q(0,1)$, $1<q<\infty$, the threshold is $1/q$.
\end{itemize}

\subsection{Background and related work}

\emph{Stability for the Calder\'on problem.}
Uniqueness was established in dimension $d\ge3$ in \cite{SylvesterUhlmann1987} and in the plane in \cite{AstalaPaivarinta2006,Nachman1996}; see \cite{Uhlmann2009} for a survey. Quantitative logarithmic stability was proved by Alessandrini \cite{Alessandrini1988} and shown to be optimal by Mandache \cite{Mandache2001}, whose entropy comparison was generalized in \cite{DiCristoRondi2003,KochRulandSalo2021,SarieddineJimenez2026}. Logarithmic estimates with exponents depending on the regularity were obtained in \cite{IsaevNovikov2012,Novikov2011,Santacesaria2013}, and stability for planar conductivities of low regularity in \cite{BarceloFaracoRuiz2007,ClopFaracoRuiz2010,FaracoPrats2018}. For $m$ bounded derivatives in dimension $d$, Mandache's bound limits the logarithmic exponent to $(2d-1)m/d$ \cite{KochRulandSalo2021,Mandache2001,Novikov2011}, and the optimal exponent remains open.

Deterministically, stability can be improved by restricting the a priori class. Lipschitz stability holds for piecewise constant conductivities on a fixed partition \cite{AlessandriniVessella2005,BerettaFrancini2011,Harrach2019}, for general finite-dimensional subspaces and manifolds, also with finitely many measurements \cite{AlbertiArroyoSantacesaria2023,AlbertiSantacesaria2019,AlbertiSantacesaria2022,Bourgeois2013}, and for polygonal or polyhedral inclusions \cite{AspriBerettaFranciniVessella2022,BerettaFranciniVessella2021}. The constant, however, grows at least exponentially with the number of parameters $N$, as $\exp(cN^{1/(2d-1)})$ \cite{Rondi2006}. Lipschitz stability was also proved on infinite-dimensional classes in the unit ball where interior differences are controlled by boundary values \cite{GardeHirvensaloHyvonen2026}, a mechanism unavailable when $\gamma=1$ near $\partial\Omega$. Other improvements use an additional energy or frequency parameter to obtain H\"older--logarithmic estimates \cite{Isakov2011,Santacesaria2015}.

\emph{Randomness, Bayesian priors, and operator learning.}
Probabilistic ideas enter inverse problems in several distinct ways. In \cite{AlbertiPolettiSannaSantacesaria2026,AlbertiSannaSantacesaria2026,AlbertiSantacesaria2021} randomness lies in the \emph{measurements}. In \cite{DeHoopEtAl2023}, probabilistic local Lipschitz stability in two-dimensional electrical impedance tomography is obtained by randomizing the geometry of a finite-dimensional partition and the anisotropy directions. In inverse problems for random media \cite{LassasPaivarintaSaksman2008} one recovers deterministic statistics of a random field from a single realization, and in stochastic inverse problems \cite{LiOpreaWangYang2024} one recovers the law of the unknowns from the law of the data. Here instead we fix the forward map $\gamma\mapsto\Lambda_\gamma$ for scalar conductivities and recover an individual draw $\gamma$ from a single law on an infinite-dimensional class: a Sobolev ball ($d\ge3$) or the bounded measurable conductivities ($d=2$).

Placing a prior $\mu$ on the unknown is standard in Bayesian inverse problems \cite{Nickl2023,Stuart2010}. However, \emph{Bayesian well-posedness} \cite{DunlopStuart2016,Sprungk2020,Stuart2010} concerns continuity of the posterior distribution with respect to the data for a fixed noise model, and says nothing about the modulus of $F^{-1}$ on sets of large prior mass. Likewise, nonparametric posterior contraction rates for the Calder\'on problem are logarithmic, which is minimax optimal \cite{AbrahamNickl2019}, and the local moduli of \cite{KnapikSalomond2018} control sets of large \emph{posterior} mass around a fixed truth, whereas $\omega_{\mu,\eta}$ controls all pairs in a set of large \emph{prior} mass without a noise model. On the other hand, our laws of random dimension are \emph{randomly truncated sieve priors} \cite{ArbelGayraudRousseau2013,FuruyaKowWang2026,GiordanoNickl2020,Ray2013}, for which calibrating the truncation tail to the ill-posedness of the forward map is an established principle \cite{Ray2013}.

Closer to our question, Alberti, Capdeboscq, and Privat \cite{AlbertiCapdeboscqPrivat2020} randomize the basis coefficients of the unknown and show that the resulting stability constant vanishes for compact linear operators, suggesting that nonlinearity might play a decisive role. Our diagonal model shows instead that the decisive factor is the structure of the population (sieve versus diffuse Gaussian). Finally, our perspective is motivated by data-driven reconstruction and operator learning \cite{Antun2020,Arridge2019,DeHoopKovachkiLassasNelsen2025}, where the survey \cite{NelsenYang2025} discusses heuristically how distributional criteria can bypass worst-case instabilities.

\emph{High-probability stability in analysis and complexity.}
Optimizing worst-case performance outside a set of measure at most $\eta$ has precedents outside PDE inverse problems. Examples are the \emph{probabilistic setting} of information-based complexity \cite{NovakWozniakowski2008,Wozniakowski1986} (including probabilistic Kolmogorov widths \cite{Maiorov1994} and Gaussian solvability of unbounded linear problems \cite{KonRitterWerschulz1991}), quantitative Lusin--Lipschitz regularity \cite{CrippaDeLellis2008}, analog compression with Lipschitz decoders for random-dimension sources \cite{WuVerdu2010}, and generic almost-surely injective projections \cite{BaranskiGutmanSpiewak2020,BaranskiGutmanSpiewak2026}. Analogous transitions from worst-case to high-probability behaviour occur in dispersive PDEs with random initial data \cite{BurqTzvetkov2008} and for probabilistic condition numbers \cite{BurgisserCucker2013}. What distinguishes the present work is that we fix a severely ill-posed PDE forward map, analyze the global pairwise modulus on infinite-dimensional classes of smooth and of bounded measurable conductivities, and characterize which classes and populations admit stability with high probability.

\subsection{Structure of the paper}
Section~\ref{sec:setting} introduces the framework of stability with high probability and states our results on the diagonal model and on the Calder\'on problem. Section~\ref{sec:theory} develops the general theory, together with the example of H\"older stability without Lipschitz stability. Section~\ref{sec:discussion} summarizes all models in Table~\ref{tab:models} and discusses open problems, and Section~\ref{sec:proofs} collects the proofs.

\section{Setting and main results}\label{sec:setting}

\subsection{Stability with high probability}\label{sec:framework}
Throughout the paper, $(X,d_X)$ and $(Y,d_Y)$ are metric spaces, $F:X\to Y$ is the forward map, and $K\subseteq X$ is the nonempty class of admissible unknowns. We assume that $(K,d_X)$ is a Polish metric space, namely separable and complete, and that the restriction of $F$ to $K$ is continuous and injective. If $K$ is compact, it follows that $F^{-1}$ is continuous on $F(K)$. All classes considered below are compact except for $K=\ell^2$ in Proposition~\ref{prop:A1} and $(\mathcal A_\lambda(D),L^2(\Omega))$ in Theorem~\ref{thm:calderon-linfty}. A Borel probability measure $\mu$ on $K$ is called a \emph{population}, a \emph{law}, or a \emph{prior}, without distinction. Its \emph{support} $\operatorname{supp}\mu$ is the smallest closed subset of $K$ of full measure, an \emph{atom} is a point of positive measure, and $\mu$ is \emph{atomless} if it has no atoms.

For $A\subseteq K$ and $t\ge0$ we set
\begin{equation}\label{e21}
 \omega_A(t)=\sup\{d_X(x_1,x_2):x_1,x_2\in A,\ d_Y(F(x_1),F(x_2))\le t\},
\end{equation}
with the convention $\sup\varnothing=0$.

A \emph{rate function} is a continuous nondecreasing function $\varphi:[0,\infty)\to[0,\infty)$ with $\varphi(0)=0$ and $\varphi(t)>0$ for $t>0$. It prescribes the shape of the stability estimate we look for: on a stable set, the error in the unknown is at most a constant multiple of $\varphi$ evaluated at the error in the data. The constant may depend on the set, but the shape $\varphi$ is fixed in advance. The main examples are $\varphi(t)=t$ (Lipschitz) and $\varphi(t)=t^\theta$ with $\theta\in(0,1)$ (H\"older). For $A\subseteq K$ we set
\begin{equation}\label{e22}
 L^\varphi(A)=\sup_{\substack{x_1,x_2\in A\\x_1\ne x_2}}
 \frac{d_X(x_1,x_2)}{\varphi\big(d_Y(F(x_1),F(x_2))\big)}\in[0,\infty],
\end{equation}
where the denominator is positive because $F$ is injective on $K$. We say that $A$ is \emph{$\varphi$-stable} if $L^\varphi(A)<\infty$, that is, if $\omega_A(t)\le L^\varphi(A)\varphi(t)$ for every $t\ge0$ with a finite constant. When $\varphi(t)=t$ we simply write $L(A)$, the Lipschitz constant of $F^{-1}$ on $F(A)$, and we call $A$ Lipschitz-stable; when $\varphi(t)=t^\theta$ we call $A$ H\"older-stable with exponent $\theta$.

\begin{definition}[Typical-set stability]\label{def:21}
Let $\mu$ be a Borel probability measure on $K$ and $\eta\in[0,1)$. The \emph{typical-set modulus} and the \emph{typical-set stability constant} of $\mu$ at confidence level $1-\eta$ are
\[
 \omega_{\mu,\eta}(t)=\inf_{\substack{A\subseteq K\ \mathrm{Borel}\\\mu(A)\ge1-\eta}}\omega_A(t),
 \qquad L^\varphi_{\mu,\eta}=\inf_{\substack{A\subseteq K\ \mathrm{Borel}\\\mu(A)\ge1-\eta}}L^\varphi(A).
\]
We write $L_{\mu,\eta}$ when $\varphi(t)=t$. We say that $\mu$ is \emph{$\varphi$-stable with high probability} if $L^\varphi_{\mu,\eta}<\infty$ for every $\eta\in(0,1)$, and we call $\eta\mapsto L^\varphi_{\mu,\eta}$ the confidence cost of $\mu$. When $\varphi(t)=t$, respectively $\varphi(t)=t^\theta$ with $\theta\in(0,1)$, we say that $\mu$ is Lipschitz, respectively H\"older, stable with high probability.
\end{definition}

Here $A$ is the set that is retained after discarding a Borel set of probability at most $\eta$; it contains the typical draws of $\mu$. Clearly, $\omega_{\mu,\eta}\le\omega_{\mu,0}\le\omega_K$ and $\omega_{\mu,\eta}(t)\le L^\varphi_{\mu,\eta}\varphi(t)$ whenever the constant is finite. In $\omega_{\mu,\eta}(t)$ the optimal set may depend on $t$, whereas $L^\varphi_{\mu,\eta}<\infty$ provides, for every $\varepsilon>0$, a single set $A$ with $\mu(A)\ge1-\eta$ such that $\omega_A(t)\le (L^\varphi_{\mu,\eta}+\varepsilon)\varphi(t)$ for every $t\ge0$. Our positive stability estimates give such a common set. The estimate on $A$ controls \emph{every} pair of its points, a stronger requirement than bounding the ratio in \eqref{e22} for most pairs with respect to $\mu\otimes\mu$.

Note that the \emph{qualitative} version of high-probability continuity is automatic: every Borel probability measure on a Polish space is tight \cite[Section~17]{Kechris1995}, so for every $\eta\in(0,1)$ there exists a compact set $K_\eta\subseteq K$ with $\mu(K_\eta)\ge1-\eta$, on which the continuous injection $F$ has a uniformly continuous inverse. Hence $\omega_{\mu,\eta}(t)\to0$ as $t\downarrow0$ for every $\eta>0$, even when $K$ is noncompact and $\omega_K(t)$ does not tend to zero (as in Proposition~\ref{prop:A1} and Theorem~\ref{thm:calderon-linfty}). The mathematical content of our question therefore lies entirely in the quantitative \emph{rate}.

\emph{Admissible populations.}
A Borel probability measure $\mu$ on $K$ is called \emph{admissible} if it has full support and no atoms, that is, if
\begin{equation}\label{e23}
 \operatorname{supp}\mu=K \qquad\text{and}\qquad \mu(\{x\})=0\quad\text{for every }x\in K .
\end{equation}
Both conditions exclude trivial answers to our question. If $\operatorname{supp}\mu=K'$ is a proper closed subset of $K$, then $\omega_{\mu,0}\le\omega_{K'}$, and an improvement of stability may simply reflect the stronger a priori information $x\in K'$. For an atomic example take $\mu=\sum_{j\ge1}2^{-j}\delta_{x_j}$ with $(x_j)$ dense in $K$: this measure has full support, yet the finite sets $\{x_1,\ldots,x_J\}$ have probability at least $1-2^{-J}$ and Lipschitz inverses. The next lemma shows that stability bounds pass from a set to its closure; since sets of full probability for a full-support population are dense, discarding sets of probability zero does not help.

\begin{lemma}[Stability under closure]\label{lem:22}
Let $A\subseteq K$ and let $\overline A$ denote its closure in $K$.
\begin{enumerate}[label=(\alph*)]
\item $L^\varphi(A)=L^\varphi(\overline A)$ for every rate function $\varphi$.
\item $\omega_{\overline A}(t')\le\omega_A(t)$ whenever $0<t'<t$.
\end{enumerate}
If $\mu$ has full support on $K$ and $A$ is a Borel set of full $\mu$-measure, then $\overline A=K$. In particular, $L^\varphi_{\mu,0}=L^\varphi(K)$ and $\omega_{\mu,0}(t)\ge\omega_K(t')$ for $0<t'<t$.
\end{lemma}

Part~(a) applies in particular to $\varphi(t)=t$ and to $\varphi(t)=t^\theta$: the inverse map is Lipschitz, or H\"older, continuous on a set of full probability if and only if it is so on the whole class $K$, with the same optimal constant. For admissible populations the relevant question is therefore what happens for $\eta>0$, and question~(Q) of the Introduction takes the following precise form. Suppose that $\omega_K$ is logarithmic. Does there exist an admissible population that is Lipschitz stable with high probability? And, for a given population, how does its confidence cost grow as $\eta\to0$?

\begin{example}[A scalar example]\label{ex:23}
Let $K=[0,1]$ with the Euclidean distance, $s>0$, $F(0)=0$, and $F(x)=\exp(-(s+1)x^{-1/s})$ for $x\in(0,1]$. Its inverse $g(y)=(s+1)^s(\log(1/y))^{-s}$ is concave on $(0,F(1)]$, so $\omega_K(t)=g(t)$ for $0<t\le F(1)$, yet Lebesgue measure is admissible and $F^{-1}$ is Lipschitz on $F([\eta,1])$ because the instability is isolated at $x=0$. By contrast, in our infinite-dimensional problems instability is ubiquitous and the retained compact sets are nowhere dense. While every atomless Borel probability measure on a separable metric space assigns mass at least $1-\eta$ to some closed nowhere dense set \cite{MarczewskiSikorski1949,Oxtoby1980}, the analytical content here is that stability forces this structure: every H\"older-stable subset of the ellipsoid $E_s$ of Section~\ref{sec:diagonal} (Theorem~\ref{thm:24}(a)), every Lipschitz-stable subset of the class $\Gamma_r$ of Section~\ref{sec:calderon} (Remark~\ref{rem:nowhere-dense}), and every subset of the class $\mathcal A_\lambda(D)$ with uniformly continuous inverse (Theorem~\ref{thm:calderon-linfty}(a)) is necessarily nowhere dense.
\end{example}

\subsection{A model problem: a diagonal operator}\label{sec:diagonal}
Before turning to the Calder\'on problem, we illustrate the mechanism on a linear model with exponentially decaying singular values. Let $(e_j)_{j\ge1}$ be the canonical basis of $\ell^2=\ell^2(\mathbb N)$, let $\alpha,s>0$, and consider
\[
 T_\alpha x=\sum_{j\ge1}e^{-\alpha j}x_j e_j,\qquad
 E_s=\left\{x\in\ell^2:\|x\|_s^2=\sum_{j\ge1}j^{2s}x_j^2\le1\right\}.
\]
Write $P_m$ for the orthogonal projection onto $\operatorname{span}\{e_1,\ldots,e_m\}$ and $E_{s,m}=P_m E_s$, an $m$-dimensional ellipsoid contained in $E_s$. The ellipsoid $E_s$ is compact in $\ell^2$: it is closed, each $E_{s,m}$ is compact, and $\sup_{x\in E_s}\|(I-P_m)x\|_{\ell^2}\le(m+1)^{-s}$, so that $E_s$ is totally bounded. The operator $T_\alpha$ is continuous and injective, so Section~\ref{sec:framework} applies with $X=Y=\ell^2$, $F=T_\alpha$, and $K=E_s$. On the whole space the inverse on $T_\alpha(\ell^2)$ is unbounded, since $T_\alpha e_j\to0$ while $\|e_j\|=1$, and by linearity $\omega_{\ell^2}(t)=\infty$ for every $t>0$. On $E_s$ the modulus is logarithmic, as we see below, whereas on each $E_{s,m}$ the inverse is Lipschitz with constant $e^{\alpha m}$, since only the first $m$ singular values are involved.

This suggests a population in which the dimension is random. Fix $\beta>0$ and let $M$ be an $\mathbb N$-valued random variable with $\mathbb P(M\ge m)=e^{-\beta(m-1)}$ for $m\ge1$. Conditionally on $M=m$, draw $x$ uniformly from the $m$-dimensional ellipsoid $E_{s,m}$. Its law is the randomly truncated sieve prior \cite{ArbelGayraudRousseau2013,Ray2013}
\begin{equation}\label{e24}
 \mu_\beta=\sum_{m\ge1}(1-e^{-\beta})e^{-\beta(m-1)}\nu_m ,
\end{equation}
where $\nu_m$ is normalized $m$-dimensional Lebesgue measure on $E_{s,m}$. A convex combination of probability measures such as \eqref{e24} is called a mixture; we call the sets $E_{s,m}$, on which its components are concentrated, the models.

\begin{theorem}[Diagonal model]\label{thm:24}
Let $\alpha,s,\beta>0$. The probability measure $\mu_\beta$ is admissible on $E_s$, and the following hold.
\begin{enumerate}[label=(\alph*)]
\item \emph{(The instability is everywhere.)} There is a constant $C=C(\alpha,s)>0$ such that, for every nonempty relatively open set $V\subseteq E_s$, there are $c_V,t_V>0$ with
\[
 c_V(\log(1/t))^{-s}\le\omega_V(t)\le\omega_{E_s}(t)\le C(\log(1/t))^{-s},
 \qquad 0<t<t_V .
\]
Thus every subset of $E_s$ on which the inverse is H\"older continuous is nowhere dense. Taking $V=E_s$ gives $\omega_{E_s}(t)\asymp(\log(1/t))^{-s}$ as $t\downarrow0$, with constants depending only on $\alpha,s$. For every full-support Borel probability measure on $E_s$ and every Borel set $A$ of full probability, we have $\omega_A(t)=\omega_{E_s}(t)$ for all $t>0$.
\item \emph{(Lipschitz stability with high probability.)} For $0<\eta<1$, put $J_\eta=\lceil\beta^{-1}\log(1/\eta)\rceil$ and $A_\eta=E_{s,J_\eta}$. This set has probability $1-e^{-\beta J_\eta}\ge1-\eta$ and attains the optimal Lipschitz constant
\[
 L_{\mu_\beta,\eta}=L(A_\eta)=e^{\alpha J_\eta}\le e^\alpha\eta^{-\alpha/\beta}.
\]
At each fixed $\eta$ there exist $c_\eta,t_\eta>0$ such that
\[
 c_\eta t\le\omega_{\mu_\beta,\eta}(t)\le\omega_{A_\eta}(t)\le e^{\alpha J_\eta}t,
 \qquad 0<t<t_\eta .
\]
The two upper bounds hold for every $t\ge0$.
\end{enumerate}
\end{theorem}

By part~(a), the logarithmic instability is present in every nonempty relatively open subset of $E_s$, and it is not affected by discarding sets of probability zero. In part~(b), $J_\eta$ is the smallest dimension that $M$ exceeds with probability at most $\eta$, and the lower bound on $\omega_{\mu_\beta,\eta}$ shows that the linear rate cannot be improved at a fixed confidence level. The confidence cost is polynomial in $1/\eta$ because the Lipschitz constants $e^{\alpha m}$ of the models and the reciprocals of their probabilities grow at the same exponential scale. For a noise level $t$, choosing $\eta=t^a$ with $0<a<\beta/\alpha$ gives a modulus at most $e^\alpha t^{1-a\alpha/\beta}$ on a set whose probability tends to one as $t\to0$, compared with the deterministic rate $(\log(1/t))^{-s}$.

By part~(a), the exceptional set $E_s\setminus E_{s,J_\eta}$ is open and dense, in contrast to Example~\ref{ex:23}. Notice also that $T_\alpha$ is linear and compact: high-probability Lipschitz stability therefore does not require nonlinearity of the forward map (cf.\ \cite{AlbertiCapdeboscqPrivat2020}). Finally, the finite-dimensional models supporting $\mu_\beta$ are nested; Theorem~\ref{thm:31} shows that such a representation by nested stable sets characterizes high-probability stability in general.

Under the \emph{sparse} law of Theorem~\ref{thm:24}, only finitely many coordinates are active in each draw. The outcome is different for a \emph{diffuse} law, in which all coordinates are active: when all coordinates are drawn independently from a Gaussian law on $\ell^2$, discarding a set of small probability yields a finite modulus, but its order remains logarithmic.

\begin{proposition}[A Gaussian population for the diagonal model]\label{prop:A1}
Let $k>1/2$ and $0<c_1j^{-k}\leq\sigma_j\leq c_2j^{-k}$ for $j\geq1$. Let $\mu_G$ be the law of $\xi=\sum_{j\geq1}\sigma_j Z_j e_j$, where the $Z_j$ are independent standard Gaussian variables, and put $r=k-1/2$. Then $\mu_G$ is admissible on $\ell^2$, and every Borel set $A$ of full $\mu_G$-measure satisfies $\omega_A(t)=\infty$ for all $t>0$. There are constants $c,C,c_*>0$ depending only on $\alpha,k,c_1,c_2$ such that, for every $0<\eta<1$ and $0<t<c_*\sqrt{1-\eta}$,
\[
 c(1-\eta)[\log(1/t)]^{-r}
 \leq\omega_{\mu_G,\eta}(t)
 \leq C[\log(e/\eta)]^{1/2}[\log(1/t)]^{-r}.
\]
The upper bound holds on a single compact set of probability at least $1-\eta$. Every Borel set on which the inverse is H\"older continuous with any exponent $\theta\in(0,1]$ has $\mu_G$-measure zero.
\end{proposition}

Thus stability with high probability depends on the population, and not only on the forward map. The structure of the bound in Proposition~\ref{prop:A1} (an exponent determined by the decay of the Gaussian measure together with the confidence factor $[\log(e/\eta)]^{1/2}$) parallels Maiorov's probabilistic Kolmogorov widths for Sobolev classes under Gaussian measures \cite{Maiorov1994} and the average-case solvability of unbounded linear problems \cite{KonRitterWerschulz1991}.

\subsection{The Calder\'on problem}\label{sec:calderon}
Let $d\ge3$, let $\Omega\subset\mathbb R^d$ be a bounded domain with smooth boundary, let $D$ be a nonempty open set with $\overline D\subset\Omega$, and fix $s>d/2+2$ and $r>0$. All functions are real-valued. The Sobolev space $H^s(\mathbb R^d)$ is endowed with the norm
\[
 \|u\|_{H^s}^2=\int_{\mathbb R^d}(1+|\xi|^2)^s|\widehat u(\xi)|^2\,d\xi,
 \qquad \widehat u(\xi)=\int_{\mathbb R^d}u(x)e^{-2\pi i\xi\cdot x}\,dx.
\]
We denote by $H_0^s(D)$ the closure of $C_c^\infty(D)$ in $H^s(\mathbb R^d)$. Our a priori class is
\[
 \Gamma_r=\bigl\{e^{2u}:u\in H^s_0(D),\ \|u\|_{H^s}\le r\bigr\}.
\]
Here $u=\tfrac12\log\gamma$, which we call the log-conductivity. Since $s>d/2+2$, Sobolev embedding gives $\gamma\in C^2(\overline\Omega)$ and a common bound $\lambda^{-1}\le\gamma\le\lambda$ with $\lambda=\lambda(d,s,r)\ge1$. Each $u$ vanishes outside $\overline D$, so every $\gamma\in\Gamma_r$ equals $1$ on $\Omega\setminus\overline D$, hence near $\partial\Omega$.

For a conductivity $\gamma\in L^\infty(\Omega)$ with positive essential infimum, the Dirichlet-to-Neumann map $\Lambda_\gamma:H^{1/2}(\partial\Omega)\to H^{-1/2}(\partial\Omega)$ is defined by
\[
 \langle\Lambda_\gamma f,g\rangle=\int_\Omega\gamma\nabla u_f\cdot\nabla v\,dx,
\]
where $u_f\in H^1(\Omega)$ solves $\operatorname{div}(\gamma\nabla u_f)=0$ in $\Omega$ with trace $f$, and $v\in H^1(\Omega)$ has trace $g$. Data errors are measured in the operator norm $\|\cdot\|_*$ of $\mathcal L(H^{1/2}(\partial\Omega),H^{-1/2}(\partial\Omega))$.

Section~\ref{sec:framework} applies with $X=K=\Gamma_r$ endowed with the $L^\infty(\Omega)$ distance, which is the one used in the classical stability and instability estimates \cite{Alessandrini1988,Mandache2001}, with $Y=\mathcal L(H^{1/2}(\partial\Omega),H^{-1/2}(\partial\Omega))$ endowed with the distance induced by $\|\cdot\|_*$, and with $F(\gamma)=\Lambda_\gamma$: the class $\Gamma_r$ is compact, and $\gamma\mapsto\Lambda_\gamma$ is continuous and injective on it (Lemma~\ref{lem:pde} and Corollary~\ref{cor:inj}). Accordingly, for $A\subseteq\Gamma_r$ the modulus $\omega_A$ in \eqref{e21} and the constants $L(A)$ and $L_{\mu,\eta}$ refer to the $L^\infty(\Omega)$ distance. The $L^2(\Omega)$ distance induces the same topology on $\Gamma_r$ (Lemma~\ref{lem:pde}(b)), so that open sets, supports, and admissibility have the same meaning for either distance.

Some of the statements below involve a Lebesgue norm other than the one defining the framework. For $p\in\{2,\infty\}$, we say that a set $A$ of conductivities is Lipschitz-stable in $L^p$ if there is a finite constant $L$ such that $\|\gamma_1-\gamma_2\|_{L^p(\Omega)}\le L\|\Lambda_{\gamma_1}-\Lambda_{\gamma_2}\|_*$ for all $\gamma_1,\gamma_2\in A$, and we call the least such $L$ the Lipschitz constant of $A$ in $L^p$. On $\Gamma_r$, Lipschitz stability in $L^\infty$ is Lipschitz stability in the sense of Section~\ref{sec:framework}. Since $\|\cdot\|_{L^2(\Omega)}\le|\Omega|^{1/2}\|\cdot\|_{L^\infty(\Omega)}$, it implies Lipschitz stability in $L^2$, so that a negative result for sets that are Lipschitz-stable in $L^2$ is the stronger one.

\begin{theorem}\label{thm:25}
Let $d,\Omega,D,s,r$ be as above, and equip $\Gamma_r$ with the $L^\infty(\Omega)$ distance.
\begin{enumerate}[label=(\alph*)]
\item \emph{(Logarithmic bounds.)} There exist $c,C>0$, $0<t_0<1$, and $0<\nu<1$ such that
\[
 c(\log(1/t))^{-(2d-1)\lceil s\rceil/d}\le \omega_A(t)\le \omega_{\Gamma_r}(t)
 \le C(\log(1/t))^{-\nu},\qquad 0<t<t_0,
\]
for $A=\Gamma_r$ and for every Borel set $A\subseteq\Gamma_r$ of full probability under a law with full support on $\Gamma_r$. The constants are independent of $A$ and the law.
\item \emph{(Lipschitz stability with high probability.)} For each $\kappa>0$ there exist an admissible Borel probability measure $\mu$ on $\Gamma_r$, concentrated on $C^\infty$ conductivities, and a constant $C_0>0$ such that for every $0<\eta<1$ there is a compact nowhere dense set $A_\eta\subseteq\Gamma_r$ with $\mu(A_\eta)\ge1-\eta$ and
\[
 \|\gamma_1-\gamma_2\|_{L^\infty(\Omega)}\le C_0\eta^{-\kappa}\|\Lambda_{\gamma_1}-\Lambda_{\gamma_2}\|_*,
 \qquad \gamma_1,\gamma_2\in A_\eta.
\]
\end{enumerate}
\end{theorem}

The upper bound in part~(a) is Alessandrini's stability estimate \cite{Alessandrini1988}, which applies because the conductivities in $\Gamma_r$ are uniformly elliptic and bounded in $H^s(\Omega)$ with $s>d/2+2$. The lower bound follows from Mandache's instability estimate \cite{Mandache2001} (cf.\ \cite{KochRulandSalo2021}) for conductivities with $\lceil s\rceil$ bounded derivatives (Proposition~\ref{prop:baseline}(b)). Part~(b) relies on the Liouville transform, which turns the conductivity $\gamma=e^{2u}$ into the Schr\"odinger potential $q(u)=\Delta u+|\nabla u|^2$ with the same boundary data, and on the complex geometrical optics estimate of \cite{AlbertiSantacesaria2019}.

The measure $\mu$ in part~(b) is constructed as in the diagonal model. Fix an $H^s_0(D)$-orthonormal basis $(\phi_j)_{j\ge1}\subset C_c^\infty(D)$, and for $m\ge1$ consider the finite-dimensional model
\[
 \Gamma_{r,m}=\bigl\{\exp\bigl(2\textstyle\sum_{j=1}^m a_j\phi_j\bigr):a\in\mathbb R^m,\ |a|_2\le r\bigr\}\subseteq\Gamma_r ,
\]
where $|a|_2$ is the Euclidean norm of $a$ and, by orthonormality, the $H^s$ norm of $\sum_ja_j\phi_j$ (in Section~\ref{sec:pdeproof} this set is denoted by $\Phi(U_{r,m})$). Since $q(u)$ is quadratic in $u$, the Liouville transform maps $\Gamma_{r,m}$ into a finite-dimensional space of potentials, and the Lipschitz estimate of \cite{AlbertiSantacesaria2019} gives nondecreasing constants $B_m\to\infty$ such that $\|\gamma_1-\gamma_2\|_{L^\infty(\Omega)}\le B_m\|\Lambda_{\gamma_1}-\Lambda_{\gamma_2}\|_*$ for $\gamma_1,\gamma_2\in\Gamma_{r,m}$ (Lemma~\ref{lem:model}). To sample from $\mu$, draw a random dimension $M$ with tail
\begin{equation}\label{e25}
 \mathbb P(M\ge m)= (B_1/B_m)^{1/\kappa},\qquad m\ge1.
\end{equation}
Conditional on $M=m$, draw $a=(a_1,\ldots,a_m)$ uniformly from $\{a\in\mathbb R^m:|a|_2\le r\}$ and set $\gamma=\exp(2\sum_{j=1}^m a_j\phi_j)\in\Gamma_{r,m}$. The retained set is $A_\eta=\Gamma_{r,J_\eta}$, where $J_\eta=\min\{j\ge1:\mathbb P(M>j)\le\eta\}$. The tail \eqref{e25} is calibrated so that the models whose constant $B_m$ exceeds $B_1\eta^{-\kappa}$ have total probability less than $\eta$, which gives $B_{J_\eta}\le B_1\eta^{-\kappa}$. This calibrated sieve prior (cf.\ \cite{FuruyaKowWang2026,GiordanoNickl2020,Ray2013}) depends on the forward map and on the basis; Theorem~\ref{thm:32}(b) similarly yields any prescribed divergent bound on the confidence cost, up to a constant.

By contrast, for a natural non-calibrated prior on the same Sobolev ball, high-probability Lipschitz stability fails completely. As in the diagonal model of Section~\ref{sec:diagonal}, a diffuse Gaussian law cannot concentrate on Lipschitz-stable sets. Here the obstruction comes from the derivative of the Dirichlet-to-Neumann map in directions supported in the interior: the effect on the boundary data of a perturbation supported in a small interior ball is controlled by its $L^1$ norm, which can be much smaller than its $L^2$ norm.

\begin{proposition}[A conditioned Gaussian log-conductivity]\label{prop:gauss-pde}
In the setting of Theorem~\ref{thm:25}, let $U$ be a centred Gaussian random variable in $H=H^s_0(D)$ with injective trace-class covariance. Let $\mu$ be the law of $\gamma=e^{2U}$ conditional on $\|U\|_H\le r$. Then $\mu$ is admissible on $\Gamma_r$. Every Borel subset of $\Gamma_r$ that is Lipschitz-stable in $L^2$, and in particular every Lipschitz-stable Borel subset, has $\mu$-measure zero. Consequently $L_{\mu,\eta}=\infty$ for every $0\le\eta<1$.
\end{proposition}

\begin{remark}[Nowhere density of Lipschitz-stable sets in $\Gamma_r$]\label{rem:nowhere-dense}
In Theorem~\ref{thm:25}(b), each retained set $A_\eta$ is nowhere dense in $\Gamma_r$. In fact, the derivative argument behind Proposition~\ref{prop:gauss-pde} shows that every subset $A\subseteq\Gamma_r$ that is Lipschitz-stable in $L^2$, and hence every Lipschitz-stable subset, is nowhere dense in $\Gamma_r$; the verification is given at the end of Section~\ref{sec:pde-gauss-proof}.
\end{remark}

We next turn to discontinuous conductivities in dimension $d=2$, without any smoothness assumption. Let $\Omega\subset\mathbb R^2$ be a bounded simply connected domain with smooth boundary, let $D\Subset\Omega$ be a nonempty open square, and fix $\lambda>1$. Consider the class of bounded measurable conductivities
\[
 \mathcal A_\lambda(D)=\bigl\{\gamma\in L^\infty(\Omega):\lambda^{-1}\le\gamma\le\lambda\text{ a.e.\ in }D,\ \gamma=1\text{ in }\Omega\setminus D\bigr\}.
\]
The $L^\infty(\Omega)$ norm is not separable on $\mathcal A_\lambda(D)$, so no mixture of finite-dimensional models can have full support in $L^\infty(\Omega)$. We therefore take $X=K=\mathcal A_\lambda(D)$ with the $L^2(\Omega)$ distance, which turns it into a noncompact Polish space, and keep $Y$ and $F$ as above. Because perturbations are confined to $D\Subset\Omega$, interior Meyers regularity ensures that $\gamma\mapsto\Lambda_\gamma$ is continuous from $(\mathcal A_\lambda(D),L^2(\Omega))$ to the operator norm $\|\cdot\|_*$ (Lemma~\ref{lem:linfty-cont}), whereas global injectivity on $\mathcal A_\lambda(D)$ holds by \cite{AstalaPaivarinta2006}. For $A\subseteq\mathcal A_\lambda(D)$ the modulus $\omega_A$ and the constants $L(A)$ and $L_{\mu,\eta}$ refer to the $L^2(\Omega)$ distance, and so do open sets, supports, and admissibility. Thus Lipschitz stability in the sense of Section~\ref{sec:framework} is now Lipschitz stability in $L^2$; the sets retained in part~(b) below are Lipschitz-stable in $L^\infty$ as well.

\begin{theorem}[Bounded measurable conductivities in dimension two]\label{thm:calderon-linfty}
Let $d=2$, let $\Omega\subset\mathbb R^2$ be a bounded simply connected domain with smooth boundary, let $D\Subset\Omega$ be a nonempty open square, and let $\lambda>1$. Equip $\mathcal A_\lambda(D)$ with the $L^2(\Omega)$ distance. Then $\gamma\mapsto\Lambda_\gamma$ is continuous and injective on $\mathcal A_\lambda(D)$, and the following hold.
\begin{enumerate}[label=(\alph*)]
\item \emph{(Everywhere discontinuity in $L^2$.)} For every nonempty relatively $L^2$-open subset $V\subseteq\mathcal A_\lambda(D)$, there exists $c_V>0$ such that
\[
 \omega_V(t)\ge c_V\qquad\text{for all }t>0.
\]
In particular, every subset of $\mathcal A_\lambda(D)$ on which $\Lambda_\gamma\mapsto\gamma$ is uniformly continuous (and hence every $\varphi$-stable subset for any rate function $\varphi$) is nowhere dense in $(\mathcal A_\lambda(D),L^2(\Omega))$. Moreover, there is a constant $c>0$ such that every Borel set $A\subseteq\mathcal A_\lambda(D)$ of full probability under any full-support law satisfies $\omega_A(t)\ge c$ for all $t>0$.
\item \emph{(Lipschitz stability with high probability.)} For each $\kappa>0$ there exist an admissible Borel probability measure $\mu$ on $(\mathcal A_\lambda(D),L^2(\Omega))$, concentrated on piecewise constant conductivities on nested dyadic grids in $D$, and a constant $C_0>0$ such that for every $0<\eta<1$ there is a compact nowhere dense set $A_\eta\subseteq\mathcal A_\lambda(D)$ with $\mu(A_\eta)\ge1-\eta$ and
\[
 \|\gamma_1-\gamma_2\|_{L^2(\Omega)}\le|D|^{1/2}\|\gamma_1-\gamma_2\|_{L^\infty(\Omega)}
 \le C_0\eta^{-\kappa}\|\Lambda_{\gamma_1}-\Lambda_{\gamma_2}\|_*,
 \qquad \gamma_1,\gamma_2\in A_\eta,
\]
where the first inequality holds because $\gamma_1-\gamma_2$ vanishes outside $D$.
\end{enumerate}
\end{theorem}

Part~(a) is proved by translating, by one stripe width, a conductivity that alternates between $\lambda$ and $\lambda^{-1}$ on thin parallel stripes (Lemma~\ref{lem:linfty-disc}): the two conductivities stay far apart in $L^2$, whereas their Dirichlet-to-Neumann maps become arbitrarily close. The population in part~(b) is again a randomly truncated sieve prior. Let $E_m\subseteq\mathcal A_\lambda(D)$ be the compact hypercube of conductivities constant on each of the $4^m$ dyadic subsquares of $D$ with values in $[\lambda^{-1},\lambda]$. Each $E_m$ is Lipschitz-stable in $L^\infty$ \cite{BerettaFrancini2011,Harrach2019}, with a bound $B_m$ on its Lipschitz constant in $L^\infty$ that we take nondecreasing and diverging. To sample from $\mu$, draw a level $M$ with tail $\mathbb P(M\ge m)=(B_1/B_m)^{1/\kappa}$ and assign the $4^M$ pixel values independently and uniformly on $[\lambda^{-1},\lambda]$. Cellwise averaging shows that $\bigcup_mE_m$ is dense, which gives the full $L^2$-support, and the Lipschitz constant of $A_\eta=E_{J_\eta}$ in $L^\infty$, with $J_\eta$ as before, is at most $B_1\eta^{-\kappa}$.

\begin{remark}[Bounded measurable conductivities in $d\ge3$]\label{rem:calderon-linfty-3d}
For a nonempty open cube $D\Subset\Omega\subset\mathbb R^d$ with $d\ge3$, almost every ingredient of Theorem~\ref{thm:calderon-linfty} holds verbatim on $(\mathcal A_\lambda(D),L^2(\Omega))$: forward continuity by Meyers' estimate (Lemma~\ref{lem:linfty-cont}), everywhere discontinuity in $L^2$ by interior translations (Lemma~\ref{lem:linfty-disc}), $L^2$-density of the nested models $E_m$ of conductivities constant on each of the $N_m=2^{dm}$ dyadic subcubes of $D$, and Lipschitz stability in $L^\infty$ of each finite-dimensional model $E_m$ \cite{AlessandriniVessella2005,BerettaFrancini2011,Harrach2019}. The only reason Theorem~\ref{thm:calderon-linfty} is restricted to $d=2$ is global uniqueness on the full class $\mathcal A_\lambda(D)$, which holds in the plane by~\cite{AstalaPaivarinta2006}, whereas for bounded measurable conductivities in $d\ge3$ it is not available (a counterexample to uniqueness in $d=3$ was recently announced in the preprint~\cite{OpenAI2026}). Even without global injectivity on $\mathcal A_\lambda(D)$ in $d\ge3$, the same calibrated dyadic-cube prior $\mu$ is atomless, has full $L^2$-support on $\mathcal A_\lambda(D)$, is concentrated on $\bigcup_{m\ge1}E_m$ (where $\gamma\mapsto\Lambda_\gamma$ is injective), and satisfies the estimate of Theorem~\ref{thm:calderon-linfty}(b) on the compact sets $A_\eta=E_{J_\eta}$ of probability at least $1-\eta$.
\end{remark}

\section{General theory}\label{sec:theory}

Throughout this section, $K$, $F$, and $\varphi$ are as in Section~\ref{sec:framework}.

\subsection{Necessity of the random-complexity structure}\label{sec:necessity}
The populations of Theorems~\ref{thm:24}, \ref{thm:25}, and~\ref{thm:calderon-linfty} are mixtures of laws concentrated on increasing compact Lipschitz-stable sets. The next theorem shows that this structure is also necessary for stability with high probability, for every rate function. It applies to any Borel probability measure on $K$, possibly with atoms or with a smaller support.

\begin{theorem}\label{thm:31}
Fix a rate function $\varphi$ and a Borel probability measure $\mu$ on $K$. The following conditions are equivalent.
\begin{enumerate}
\item[(i)] $\mu$ is $\varphi$-stable with high probability.
\item[(ii)] There exist Borel $\varphi$-stable sets $E_1\subseteq E_2\subseteq\cdots$ such that $\mu(\bigcup_n E_n)=1$.
\item[(iii)] There exist Borel $\varphi$-stable sets $E_1\subseteq E_2\subseteq\cdots$, weights $p_n\geq0$ with $\sum_n p_n=1$, and Borel probability measures $\nu_n$ with $\nu_n(E_n)=1$ whenever $p_n>0$, such that $\mu=\sum_{n:\,p_n>0}p_n\nu_n$.
\end{enumerate}
For $0<\eta<1$, in \textup{(ii)} any $E_J$ with $\mu(E_J)\ge1-\eta$ gives $L^\varphi_{\mu,\eta}\le L^\varphi(E_J)$. In \textup{(iii)}, $\mu(E_J)\ge\sum_{n\le J}p_n$, so one can take the least $J$ such that $\sum_{n>J}p_n\le\eta$.
\end{theorem}
Since $K$ is Polish, the sets $E_n$ in (ii) and (iii) may moreover be chosen compact.

Condition~(iii) describes a sampling procedure in two stages: draw a \emph{complexity level} $N$ with $\mathbb P(N=n)=p_n$ and then sample from $\nu_N$, which is concentrated on the stable set $E_N$. Given the exhaustion in (ii), conditioning $\mu$ on the successive layers $E_n\setminus E_{n-1}$ of positive mass, with $E_0=\varnothing$, gives the mixture in (iii). Conversely, in (iii) the nesting ensures that $E_J$ contains a sample from every level $n\le J$ almost surely, so one can retain the set $E_J$ whose index $J$ is the $(1-\eta)$-quantile of $N$. In the diagonal model this choice is optimal, because there every Borel subset of positive $\nu_n$-measure is as unstable as the whole set $E_n$ (see the proof of Theorem~\ref{thm:24}(b)). Structurally, condition~(ii) is analogous to rectifiability in geometric measure theory \cite{Federer1969}, where a measure is concentrated on countably many Lipschitz pieces (compare the rectifiable-set Lipschitz decoders of \cite[Section~VII]{WuVerdu2010}).

For any mixture $\mu=\sum_np_n\nu_n$ of Borel probability measures on $K$, an open set has positive $\mu$-measure exactly when it has positive $\nu_n$-measure for some $n$ with $p_n>0$. Hence
\begin{equation}\label{eq:mixture}
 \operatorname{supp}\mu=\overline{\bigcup_{n:\,p_n>0}\operatorname{supp}\nu_n},\qquad
 \mu(\{x\})=\sum_np_n\nu_n(\{x\})\quad(x\in K).
\end{equation}
We use these formulas to check that our mixtures are admissible: $\mu$ has full support when the supports of its components have a dense union, and $\mu$ is atomless when every $\nu_n$ with $p_n>0$ is atomless.

The sieve priors of Theorems~\ref{thm:24}, \ref{thm:25}, and~\ref{thm:calderon-linfty} are all instances of~\textup{(iii)} with finite-dimensional nested models: the ellipsoids $E_{s,m}$, the sets $\Gamma_{r,m}$, and the dyadic hypercubes $E_m$, respectively. The sets $E_n$ need not be finite-dimensional: for the Calder\'on problem in the unit ball, the infinite-dimensional classes in~\cite{GardeHirvensaloHyvonen2026} have the property that conductivity differences are controlled by their boundary values, so the boundary stability estimate~\cite{SylvesterUhlmann1988} yields Lipschitz stability on their compact subsets.

\subsection{Existence of stable admissible populations and the confidence cost}\label{sec:existence}
We now ask whether $K$ carries an \emph{admissible} population that satisfies the conditions of Theorem~\ref{thm:31}. A law with full support gives positive mass to every nonempty relatively open set, and an atomless law gives mass zero to every countable set. This yields a local obstruction. Suppose that some nonempty relatively open set $V\subseteq K$ contains no uncountable $\varphi$-stable set, and let $\mu$ be atomless. If $A\subseteq K$ is Borel with $\mu(A)>1-\mu(V)$, then $\mu(A\cap V)>0$, so $A\cap V$ is uncountable and therefore not $\varphi$-stable. Since stability passes to subsets, $L^\varphi(A)=\infty$. Hence $L^\varphi_{\mu,\eta}=\infty$ whenever $0\le\eta<\mu(V)$, and if $\mu$ also has full support, it is not $\varphi$-stable with high probability. The next theorem shows that this is the only obstruction. A subset of $K$ is called \emph{perfect} if it is closed in $K$ and has no isolated points.

\begin{theorem}\label{thm:32}
Fix a rate function $\varphi$.
\begin{enumerate}
\item[(a)] The following conditions are equivalent.
\begin{enumerate}
\item[(i)] There exists an admissible population on $K$ that is $\varphi$-stable with high probability.
\item[(ii)] Every nonempty relatively open subset of $K$ contains an uncountable $\varphi$-stable set.
\item[(iii)] Every nonempty relatively open subset of $K$ contains a nonempty compact perfect $\varphi$-stable set.
\end{enumerate}
\item[(b)] Assume that the conditions in \textup{(a)} hold, and let $h:(0,1)\to[1,\infty)$ be nonincreasing with $\lim_{\eta\downarrow0}h(\eta)=\infty$. Then there exist an admissible population $\mu$ and a constant $C_0>0$ such that, for every $\eta\in(0,1)$, there is a compact set $A_\eta\subseteq K$ with $\mu(A_\eta)\geq1-\eta$ and $L^\varphi(A_\eta)\leq C_0h(\eta)$.
\end{enumerate}
\end{theorem}

Condition~(ii) is the one checked in applications. Condition~(iii) is the form used in the proof (Section~\ref{sec:general-proofs}), which selects, inside the sets of a countable basis of $K$, pairwise disjoint compact perfect stable sets, each carrying an atomless probability measure; a mixture of these measures gives (i) and, for suitable weights, (b). By part~(b), an upper bound on the confidence cost can diverge arbitrarily slowly (e.g., $\eta^{-\kappa}$ or $\log\log(e^e/\eta)$): the qualitative part of question~(Q), namely the existence of an admissible population that is stable with high probability, is an intrinsic property of the inverse problem, whereas a quantitative bound depends on the population.

\begin{remark}\label{rem:33}
In all three settings of Section~\ref{sec:setting}, condition~(a)(ii) holds for $\varphi(t)=t$ via finite-dimensional models. Truncating and slightly shrinking a point in any nonempty relatively open subset $V$ of $E_s$ gives, for $m$ large, a point around which a small closed ball of $\operatorname{span}\{e_1,\ldots,e_m\}$ is contained in $V\cap E_{s,m}$, a Lipschitz-stable set. The same argument applies to $\Gamma_r$ with the models $\Gamma_{r,m}$ of Section~\ref{sec:calderon}, which are Lipschitz-stable by \cite{AlbertiSantacesaria2019} as in Lemma~\ref{lem:model}. Finally, cellwise averaging places a small closed hypercube of some dyadic level $E_m$ inside any nonempty relatively $L^2$-open subset of $\mathcal A_\lambda(D)$ (Lipschitz-stable by \cite{BerettaFrancini2011,Harrach2019}). Theorem~\ref{thm:32} therefore yields, in all three settings, admissible populations that are Lipschitz stable with high probability, with arbitrarily slowly diverging confidence cost; Theorems~\ref{thm:24}, \ref{thm:25}, and~\ref{thm:calderon-linfty} give explicit sieve priors.
\end{remark}

\subsection{H\"older without Lipschitz stability}\label{sec:pulses}
The obstruction described before Theorem~\ref{thm:32} already occurs on a compact class with a logarithmic modulus and a bounded linear forward map. In the following example, discarding sets of small probability improves the logarithmic modulus to a H\"older modulus with exponent $1/2$, but not further. The class is a union of shrinking Heaviside arcs (cf.\ \cite{EttingerSarigYomdin2008}).

Fix $\alpha,s>0$, let $(e_n)_{n\ge1}$ be the canonical basis of $\ell^2$, and take $X=L^2(0,1)$ and $Y=\ell^2$, both with norm $\|\cdot\|$. The dyadic intervals $I_n=(2^{-n},2^{1-n}]$, $n\ge1$, have length $2^{-n}$ and partition $(0,1]$. Define $F:L^2(0,1)\to\ell^2$ and, for $n\ge1$ and $u\in[0,1]$, the functions $x_{n,u}$ and the sets $K_n$ by
\begin{equation*}
\begin{gathered}
  F(x)=\sum_{n\ge1}e^{-\alpha n}n^s2^{n/2}\langle x,\mathbf 1_{I_n}\rangle\,e_n,\\
  x_{n,u}=n^{-s}2^{n/2}\,\mathbf 1_{(2^{-n},\,(1+u)2^{-n}]},\qquad
  K_n=\{x_{n,u}:0\le u\le1\},
\end{gathered}
\end{equation*}
and let $K=\bigcup_{n\ge1}K_n$. The functions $2^{n/2}\mathbf 1_{I_n}$ are orthonormal in $L^2(0,1)$ and $e^{-\alpha n}n^s\to0$, so the linear operator $F$ is compact, like $T_\alpha$. Each $x_{n,u}$ is a rescaled indicator function, namely a multiple of the indicator of the initial fraction $u$ of $I_n$. Hence $F(x_{n,u})=e^{-\alpha n}u\,e_n$ and, for $u,v\in[0,1]$,
\begin{equation}\label{eq:pulse-distances}
 \|x_{n,u}-x_{n,v}\|=n^{-s}|u-v|^{1/2},\qquad
 \|F(x_{n,u})-F(x_{n,v})\|=e^{-\alpha n}|u-v| .
\end{equation}
In particular, $u\mapsto x_{n,u}$ is a homeomorphism of $[0,1]$ onto $K_n$. Thus $K_n$ is an \emph{arc}, that is, a homeomorphic image of $[0,1]$, with endpoints $x_{n,0}=0$ and $x_{n,1}$ and diameter $n^{-s}$. We call $K_n$ the $n$-th arc, and the image $\{x_{n,u}:a\le u\le b\}$ of a subinterval $[a,b]\subseteq[0,1]$ a subarc of $K_n$, nondegenerate if $a<b$. Distinct arcs meet only at $0$. On each arc the inverse map is H\"older continuous with exponent $1/2$ and constant $n^{-s}e^{\alpha n/2}$, and no larger. The logarithmic modulus of $K$ arises, as in the diagonal model, from comparing different arcs: the $n$-th arc has diameter $n^{-s}$, while its data have size $e^{-\alpha n}$.

\begin{proposition}[H\"older without Lipschitz]\label{prop:pulses}
The operator $F$ is bounded, $K$ is compact, and $F$ is injective on $K$. Moreover, the following hold.
\begin{enumerate}
\item There are $c,C,t_0>0$, depending only on $\alpha$ and $s$, such that $c[\log(1/t)]^{-s}\le\omega_K(t)\le C[\log(1/t)]^{-s}$ for $0<t<t_0$.
\item Let $\theta\in(1/2,1]$ and $\varphi(t)=t^\theta$. Every $\varphi$-stable subset of $K$ is countable. Hence every atomless Borel probability measure $\mu$ on $K$ gives measure zero to every Borel $\varphi$-stable set, and $L^\varphi_{\mu,\eta}=\infty$ for every $\eta\in[0,1)$. In particular, no admissible population on $K$ is Lipschitz stable, or H\"older stable with an exponent larger than $1/2$, with high probability.
\item Let $\varphi(t)=t^{1/2}$. For $J\ge1$ the set $A_J=\bigcup_{n\le J}K_n$ is compact and $L^\varphi(A_J)\le2^{1/4}e^{\alpha J/2}$. Hence every Borel probability measure on $K$ is $\varphi$-stable with high probability. Let $\beta>0$, let $N$ be an $\mathbb N$-valued random variable with $\mathbb P(N\ge m)=e^{-\beta(m-1)}$ for $m\ge1$, and let $U$ be uniform on $[0,1]$ and independent of $N$. Then the law $\mu$ of $x_{N,U}$ is admissible, and $L^\varphi_{\mu,\eta}\le2^{1/4}e^{\alpha/2}\eta^{-\alpha/(2\beta)}$ for $0<\eta<1$.
\end{enumerate}
\end{proposition}

Part~(b) reflects a general mechanism. Suppose that $d_Y(F(x_1),F(x_2))\le C\,d_X(x_1,x_2)^p$ for all $x_1,x_2$ in a subset $B$ of a separable metric space, where $p>1$. Suppose also that $A\subseteq B$ satisfies $d_X(x_1,x_2)\le L\,d_Y(F(x_1),F(x_2))^\theta$ for all $x_1,x_2\in A$, with $\theta>1/p$. Combining the two bounds gives $d_X(x_1,x_2)^{p\theta-1}\ge(LC^\theta)^{-1}$ for distinct $x_1,x_2\in A$. Hence $A$ is uniformly discrete, and therefore countable. By \eqref{eq:pulse-distances}, the first bound holds on each arc $K_n$ with $p=2$ and $C=n^{2s}e^{-\alpha n}$. So a H\"older-stable set with exponent $\theta>1/2$ meets every arc in a countable set, and is itself countable.

In terms of Theorem~\ref{thm:32}, condition~(a)(ii) holds for $\varphi(t)=t^{1/2}$. Every nonempty relatively open subset of $K$ contains a nondegenerate subarc of some $K_n$: a neighbourhood of $0$ contains $K_n$ for all large $n$, since $\|x\|\le n^{-s}$ on $K_n$. Such a subarc is uncountable and $\varphi$-stable by~(c). By~(b), condition~(a)(ii) fails for $\varphi(t)=t^\theta$ with $\theta>1/2$. Finally, replace $L^2(0,1)$ by $L^q(0,1)$ with $1<q<\infty$, the factor $2^{n/2}$ in $x_{n,u}$ by $2^{n/q}$, and the factor $2^{n/2}$ in $F$ by $2^{n(1-1/q)}$. Then $\|x_{n,u}-x_{n,v}\|_{L^q}=n^{-s}|u-v|^{1/q}$, while $F(x_{n,u})=e^{-\alpha n}u\,e_n$ is unchanged. The same arguments give the proposition with $1/2$ replaced by $1/q$, with adjusted constants. Thus every exponent in $(0,1)$ occurs as the sharp threshold for the H\"older rates attainable with high probability.

\section{Discussion and open problems}\label{sec:discussion}

Table~\ref{tab:models} compares, for all models studied in this paper, the stability on sets of full probability with that on sets of probability at least $1-\eta$, contrasting calibrated sieve priors with diffuse Gaussian laws and the intermediate H\"older class of Proposition~\ref{prop:pulses}.

\begin{table}[htbp]
\centering\small
\setlength{\tabcolsep}{4pt}
\renewcommand{\arraystretch}{1.2}
\begin{tabularx}{\linewidth}{@{}>{\raggedright\arraybackslash}p{.17\linewidth}>{\raggedright\arraybackslash}p{.224\linewidth}>{\raggedright\arraybackslash}p{.203\linewidth}>{\raggedright\arraybackslash}X@{}}
\toprule
Class & Population & Full probability & Probability $\ge1-\eta$\\
\midrule
$E_s$, Thm.~\ref{thm:24} & Random dimension, geometric tail & $\asymp[\log(1/t)]^{-s}$ & Lipschitz, $L_{\mu,\eta}=e^{\alpha J_\eta}\le e^\alpha\eta^{-\alpha/\beta}$\\
$\ell^2$, Prop.~\ref{prop:A1} & Gaussian product, $\sigma_j\asymp j^{-k}$ & $=\infty$ for $t>0$ & $\asymp_\eta[\log(1/t)]^{-k+1/2}$\\
Indicators $K$, Prop.~\ref{prop:pulses} & Random arc, geometric tail & $\asymp[\log(1/t)]^{-s}$ & H\"older-$\tfrac12$, constant $\le2^{1/4}e^{\alpha/2}\eta^{-\alpha/(2\beta)}$; H\"older-$\theta$ sets have probability $0$ for $\theta>\tfrac12$\\
$\Gamma_r$, Thm.~\ref{thm:25} & Random dimension, calibrated tail & Two-sided log bounds in $L^\infty$, part~(a) & Lipschitz in $L^\infty$, constant $\le C_0\eta^{-\kappa}$\\
$\Gamma_r$, Prop.~\ref{prop:gauss-pde} & Gaussian log-conductivity conditioned on the Sobolev ball & As in Thm.~\ref{thm:25}(a) & $L_{\mu,\eta}=\infty$, even in $L^2$\\
$\mathcal A_\lambda(D)$ ($d=2$), Thm.~\ref{thm:calderon-linfty} & Random dyadic grid, calibrated tail & Discontinuous in $L^2$ ($\omega_A(t)\ge c>0$) & Lipschitz in $L^2$, constant $\le C_0\eta^{-\kappa}$; also in $L^\infty$\\
\bottomrule
\end{tabularx}
\caption{Stability for the diagonal operator, the class of Proposition~\ref{prop:pulses}, and the conductivity map. Rates are for $t\downarrow0$ and $0<\eta<1$. The third column concerns $\omega_A(t)$ for every set $A$ of full probability; the fourth gives $\omega_{\mu,\eta}(t)$ or the stability constant of a single set of probability at least $1-\eta$, as indicated.}\label{tab:models}
\end{table}

Several quantitative questions remain open.
\begin{itemize}
\item \emph{Natural and non-calibrated conductivity priors.} The sieve priors in Theorems~\ref{thm:25} and~\ref{thm:calderon-linfty} are calibrated to the forward map through the constants $B_m$ of Lemma~\ref{lem:model}, which involve implicit Fourier cutoffs $n_m$, and of~\eqref{eq:dyadic-lip}. Constructing explicit spaces (e.g., splines with inverse inequalities) for which the tail of $M$ depends only on the dimension would remove this calibration. For natural priors in electrical impedance tomography \cite{DunlopStuart2016,LassasSaksmanSiltanen2009}, Proposition~\ref{prop:gauss-pde} rules out Lipschitz stability for conditioned Gaussians on $H^s_0(D)$, but their optimal typical-set modulus (whether discarding a set of small probability improves the logarithmic exponent or yields a H\"older rate) remains open, as do the rates for Besov \cite{LassasSaksmanSiltanen2009} and random tree Besov priors \cite{KekkonenLassasSaksmanSiltanen2023}.
\item \emph{Joint dependence on $t$ and $\eta$.} When $\eta$ varies with $t$ in Theorem~\ref{thm:24}, the typical-set modulus $\omega_{\mu_\beta,\eta}(t)$, in which the retained set may depend on $t$, can be much smaller than the bound $L_{\mu_\beta,\eta}\,t$ given by a single Lipschitz-stable set: for $\eta_J=e^{-\beta J}$ and $t_J=e^{-\alpha J}J^{-s/2}$, part~(b) gives $L_{\mu_\beta,\eta_J}t_J=J^{-s/2}$, whereas part~(a) gives $\omega_{\mu_\beta,\eta_J}(t_J)\le\omega_{E_s}(t_J)\le C'J^{-s}\ll J^{-s/2}$. Determining the sharp joint behaviour of $\omega_{\mu_\beta,\eta}(t)$ in $(t,\eta)$ is open.
\item \emph{Finite measurements and statistical contraction.} Quantifying the number of measurements needed in \cite{AlbertiSantacesaria2019}, which is finite on each finite-dimensional model, as a function of $\eta$, or combining Theorem~\ref{thm:25} with random measurements \cite{AlbertiPolettiSannaSantacesaria2026}, remains open. In Bayesian inversion, where logarithmic contraction rates are minimax over $\Gamma_r$ \cite{AbrahamNickl2019}, the statistical counterpart of~(Q) is whether randomly truncated sieve priors (cf.\ \cite{Bohr2023,FuruyaKowWang2026}) yield faster posterior contraction on sets of large prior mass or in Bayes risk, with implications for operator learning \cite{DeHoopKovachkiLassasNelsen2025,NelsenYang2025}.
\item \emph{PDE classes separating H\"older from Lipschitz stability.} Natural candidates for the behaviour of Proposition~\ref{prop:pulses} in a PDE inverse problem are the conductivity inclusions $\gamma_D=1+(k-1)\mathbf 1_D$ ($k\ne1$), where the inclusion $D$ is compactly contained in $\Omega$ and has a uniformly $C^{1,\alpha}$ boundary. For them, Alessandrini's identity and interior gradient bounds \cite{LiVogelius2000} give a quadratic forward bound $\|\Lambda_{\gamma_{D_1}}-\Lambda_{\gamma_{D_2}}\|_*\le C|D_1\triangle D_2|=C'\|\gamma_{D_1}-\gamma_{D_2}\|_{L^2}^2$, which rules out H\"older exponents $\theta>1/2$ for every atomless law, by the mechanism described after Proposition~\ref{prop:pulses}. Combined with the Lipschitz stability of polygonal and polyhedral inclusions with respect to the Hausdorff distance \cite{AspriBerettaFranciniVessella2022,BerettaFranciniVessella2021}, this points to the open problem of constructing a compact class of inclusions with a logarithmic modulus \cite{DiCristoRondi2003} and H\"older stability with exponent $1/2$, in $L^2$, with high probability.
\end{itemize}

\section{Proofs}\label{sec:proofs}

\subsection{Stable exhaustions and stable admissible populations}\label{sec:general-proofs}
Both general theorems use the fact that a stability bound extends to the closure of a set. We establish this first; the comparison of moduli in the same lemma will also give the full-probability bounds in the applications.

\begin{proof}[Proof of Lemma~\ref{lem:22}]
For $L\ge0$ finite, the inequality
\[
 d_X(x,y)\le L\varphi\bigl(d_Y(F(x),F(y))\bigr)
\]
defines a closed subset of $K\times K$ by continuity of $F$ and $\varphi$. Thus it holds on $A\times A$ if and only if it holds on $\overline A\times\overline A$. The two sets admit exactly the same finite constants, proving (a), including the case of infinite optimal constant.

For (b), take $x,y\in\overline A$ with $d_Y(F(x),F(y))\le t'$ and approximate them by points of $A$. The data distances of the approximating pairs are eventually at most $t$, so passing to the limit gives $d_X(x,y)\le\omega_A(t)$. Take the supremum over $x,y$. Finally, every nonempty relatively open subset of $K$ has positive measure under a full-support law, so it meets every set of full measure. The last assertions follow from (a) and (b).
\end{proof}

In Theorem~\ref{thm:31} the stable sets supplied at different confidence levels need not be nested. Intersecting the sets in each tail of a sequence makes them nested, while summability of their exceptional probabilities controls the mass lost.

\begin{proof}[Proof of Theorem~\ref{thm:31}]
$(\mathrm{i})\Rightarrow(\mathrm{ii})$. For each $k\ge1$ choose a Borel $\varphi$-stable set $A_k$ with $\mu(K\setminus A_k)\le 2^{-k}$. Set $E_n=\bigcap_{k\ge n}A_k$. These sets are Borel and increasing, and $E_n$ is $\varphi$-stable because $E_n\subseteq A_n$. By the Borel--Cantelli lemma, $\mu$-almost every point belongs to all but finitely many $A_k$. Thus $\mu(\bigcup_n E_n)=1$.

$(\mathrm{ii})\Rightarrow(\mathrm{iii})$. Set $E_0=\varnothing$, $D_n=E_n\setminus E_{n-1}$, $p_n=\mu(D_n)$, and $\nu_n=\mu(\,\cdot\,\cap D_n)/p_n$ for $p_n>0$. The disjoint layers exhaust a set of full mass, so they give the asserted mixture.

$(\mathrm{iii})\Rightarrow(\mathrm{i})$. Nesting gives $\nu_m(E_J)=1$ for every $m\le J$ of positive weight. Hence $\mu(E_J)\ge\sum_{m\le J}p_m$. As soon as this sum reaches $1-\eta$, the set $E_J$ gives $L^\varphi_{\mu,\eta}\le L^\varphi(E_J)$ by definition. Under (ii) the same bound holds for every $J$ with $\mu(E_J)\ge1-\eta$.

For the compact strengthening, start with the exhaustion in (ii). By Lemma~\ref{lem:22}(a), the closures $\overline E_n$ are still $\varphi$-stable with the same constants. When $K$ is compact these closures already form a compact exhaustion of a set of full measure. For general Polish $K$, tightness \cite[Section~17]{Kechris1995} gives increasing compact sets $C_n$ with $\mu(C_n)\to1$ (take finite unions of compact sets of mass at least $1-2^{-n}$). The sets $G_n=\overline E_n\cap C_n$ are compact, nested, and $\varphi$-stable. Since $\mu(G_n)\ge\mu(E_n)+\mu(C_n)-1\to1$, they exhaust a set of full measure. Applying the layer construction above to these compact models gives the representation in (iii) with compact $E_n$ as well.
\end{proof}

We now turn to Theorem~\ref{thm:32}, in which the population itself is to be constructed. Two facts allow us to pass from the local hypothesis to a global population. The first controls pairs drawn from distinct compact sets.

\begin{lemma}[Gluing stable sets]\label{lem:glue}
A finite union of pairwise disjoint compact $\varphi$-stable sets is $\varphi$-stable.
\end{lemma}
\begin{proof}
It suffices to consider the case of two disjoint compact stable sets, $P_1$ and $P_2$. If either is empty the assertion is immediate. Otherwise their images are disjoint by injectivity of $F$ and compact by continuity of $F$, so $\delta=\min\{d_Y(y_1,y_2): y_i\in F(P_i)\}$ is positive. For a pair with one point in each set, the ratio in \eqref{e22} is at most $\operatorname{diam}(P_1\cup P_2)/\varphi(\delta)$, which is finite by compactness. For pairs in $P_i$ it is at most $L^\varphi(P_i)$. Thus $P_1\cup P_2$ is stable and compact, and induction gives the assertion for every finite family.
\end{proof}

The second fact concerns atomless laws: their supports are perfect, and they exist on every uncountable Polish space. It supplies the perfect sets in (a)(iii) and the components of the population in the proof of (a)(i). Here a space is called perfect if it has no isolated points.

\begin{lemma}[Atomless laws and perfect sets]\label{lem:perfect}\leavevmode
\begin{enumerate}
\item Let $\nu$ be an atomless Borel probability measure on a separable metric space $H$. Then $\operatorname{supp}\nu$ has full $\nu$-measure, and it is a nonempty closed subset of $H$ without isolated points.
\item Every uncountable Polish space carries an atomless Borel probability measure with compact support. In particular, this holds for every nonempty perfect Polish space.
\end{enumerate}
\end{lemma}
\begin{proof}
(a) The complement of $\operatorname{supp}\nu$ is the union of the open $\nu$-null sets. Since $H$ has a countable base, it is the union of countably many of them, so $\nu(\operatorname{supp}\nu)=1$. In particular, $\operatorname{supp}\nu$ is nonempty, and it is closed by definition. If $x\in\operatorname{supp}\nu$ had an open neighbourhood $U$ with $U\cap\operatorname{supp}\nu=\{x\}$, then $\nu(U)=\nu(\{x\})+\nu(U\setminus\operatorname{supp}\nu)=0$, contradicting $x\in\operatorname{supp}\nu$.

(b) Let $H$ be an uncountable Polish space. By \cite[Corollary~6.5]{Kechris1995}, there is a homeomorphic embedding $f:\{0,1\}^{\mathbb N}\to H$. Push the fair-coin product measure forward by $f$. Each singleton in Cantor space has mass $\lim_{n\to\infty}2^{-n}=0$, so the pushforward is atomless. Its support is exactly $f(\{0,1\}^{\mathbb N})$: this image is compact, and the preimage of every open neighbourhood of an image point contains a cylinder of positive mass. Finally, a nonempty perfect Polish space is uncountable by the Baire category theorem, since each of its singletons is nowhere dense.
\end{proof}

\begin{proof}[Proof of Theorem~\ref{thm:32}]
\emph{(i)$\Rightarrow$(ii).} Let $\mu$ be as in (i). By Theorem~\ref{thm:31}, there are Borel $\varphi$-stable sets $E_1\subseteq E_2\subseteq\cdots$ with $\mu(\bigcup_nE_n)=1$. Let $V\subseteq K$ be nonempty and relatively open. Full support gives $\mu(V)>0$, so $\mu(V\cap E_n)>0$ for some $n$. Since $\mu$ is atomless, every countable set is $\mu$-null. Hence $V\cap E_n$ is uncountable, and it is $\varphi$-stable as a subset of $E_n$.

\emph{(ii)$\Rightarrow$(iii).} Let $V\subseteq K$ be nonempty and relatively open. Choose $x\in V$ and $\varepsilon>0$ such that every point of $K$ at distance at most $\varepsilon$ from $x$ lies in $V$, and let $W$ be the set of points of $K$ at distance less than $\varepsilon$ from $x$. Then $W$ is nonempty and relatively open, and its closure is contained in $V$. By (ii), $W$ contains an uncountable $\varphi$-stable set $S$. Its closure $\overline S$ in $K$ is contained in $V$, and it is $\varphi$-stable by Lemma~\ref{lem:22}(a). As a closed subset of $K$ containing $S$, it is an uncountable Polish space. By Lemma~\ref{lem:perfect}(b), $\overline S$ carries an atomless Borel probability measure with compact support $P\subseteq\overline S$. By Lemma~\ref{lem:perfect}(a), $P$ is nonempty and has no isolated points, and $P$ is closed in $K$ because it is compact. Thus $P$ is a nonempty compact perfect subset of $V$, and it is $\varphi$-stable as a subset of $\overline S$.

\emph{(iii)$\Rightarrow$(i).} Since $K$ is separable, fix a countable basis $V_1,V_2,\ldots$ of nonempty relatively open sets. We construct compact sets $P_1,P_2,\ldots$ recursively. At step $k$, put
\[
 W_k=V_k\setminus\bigcup_{j<k}P_j ,
\]
so that $W_1=V_1$. The previously selected sets are compact, so $W_k$ is relatively open in $K$. If $W_k=\varnothing$, set $P_k=\varnothing$. Otherwise, (iii) gives a nonempty compact perfect $\varphi$-stable set $Q_k\subseteq W_k$, which is a nonempty perfect Polish space. Lemma~\ref{lem:perfect}(b) gives an atomless Borel probability measure $\nu_k$ on $Q_k$. Extend it by zero to $K$,
\[
 \rho_k(A)=\nu_k(A\cap Q_k)\qquad\text{for every Borel set }A\subseteq K,
\]
and let $P_k=\operatorname{supp}\rho_k$. By Lemma~\ref{lem:perfect}(a), $P_k$ is a nonempty compact subset of $Q_k$ with $\rho_k(P_k)=1$. It is $\varphi$-stable as a subset of $Q_k$, and it is disjoint from every earlier $P_j$ because $P_k\subseteq W_k$.

Let $I=\{k:P_k\ne\varnothing\}$ and $E_n=\bigcup_{k\le n}P_k$. By Lemma~\ref{lem:glue}, each $E_n$ is compact and $\varphi$-stable. Choose positive weights $p_k$, $k\in I$, summing to one, and put $\mu=\sum_{k\in I}p_k\rho_k$. Since $\rho_k(E_k)=1$ for $k\in I$, this is a mixture as in Theorem~\ref{thm:31}(iii), with zero weights for $k\notin I$. Hence $\mu$ is $\varphi$-stable with high probability. By \eqref{eq:mixture}, $\mu$ is atomless, and its support is the closure of $\bigcup_{k\in I}P_k$. This union meets every basis set $V_k$: if $k\in I$, then $P_k\subseteq V_k$; if $k\notin I$, then $W_k=\varnothing$, so the nonempty set $V_k$ is covered by the sets $P_j$ with $j<k$. Hence $\operatorname{supp}\mu=K$, and $\mu$ is admissible.

\emph{Proof of (b).} Keep the sets $P_k$, the laws $\rho_k$, the index set $I$, and the sets $E_n$ constructed above. Only the weights remain to be chosen, and every choice gives an admissible population. If $I$ is finite, every choice gives $\mu(E_{\max I})=1$, and (b) holds with $A_\eta=E_{\max I}$ and $C_0=\max\{1,L^\varphi(E_{\max I})\}$. If $I$ is infinite, enumerate its elements as $i_1<i_2<\cdots$ and write $B_m=\max\{1,L^\varphi(E_{i_m})\}$. Put $q_0=1$. Since $h(\eta)\to\infty$ as $\eta\downarrow0$, we may choose successively $0<q_m\le q_{m-1}/2$ so that $B_{m+1}\le B_1h(\eta)$ for $0<\eta<q_m$. Give $\rho_{i_m}$ the weight $p_{i_m}=q_{m-1}-q_m$. These weights are positive and sum to one, since $q_m\to0$. Given $\eta\in(0,1)$, let $J=\min\{m:q_m\le\eta\}$. The components with index larger than $i_J$ have total weight $q_J\le\eta$, so by the quantitative part of Theorem~\ref{thm:31} the compact set $A_\eta=E_{i_J}$ has $\mu(A_\eta)\ge1-q_J\ge1-\eta$. If $J\ge2$, then $\eta<q_{J-1}$, so $L^\varphi(A_\eta)\le B_J\le B_1h(\eta)$. If $J=1$, then $L^\varphi(A_\eta)\le B_1\le B_1h(\eta)$ since $h\ge1$. Thus (b) holds with $C_0=B_1$.
\end{proof}

\begin{proof}[Proof of Proposition~\ref{prop:pulses}]
By the Cauchy--Schwarz inequality, $|\langle x,\mathbf 1_{I_n}\rangle|\le2^{-n/2}\|x\mathbf 1_{I_n}\|$. Since the intervals $I_n$ partition $(0,1]$, we have $\sum_n\|x\mathbf 1_{I_n}\|^2=\|x\|^2$, so $\|F(x)\|\le\sup_n(e^{-\alpha n}n^s)\|x\|$ and $F$ is bounded. Each arc $K_n$ is compact, being the image of $[0,1]$ under the continuous map $u\mapsto x_{n,u}$. A sequence in $K$ either has infinitely many terms in one arc, and then a subsequence converging in that arc, or has a subsequence lying in arcs $K_{n_i}$ with $n_i\to\infty$. Such a subsequence converges to $0\in K$, because $\|x\|\le n^{-s}$ on $K_n$. Thus $K$ is compact. Finally, $F(x_{n,u})=e^{-\alpha n}u\,e_n$ vanishes only when $x_{n,u}=0$, and otherwise determines $n$ and $u$, so $F$ is injective on $K$.

For $J\ge1$ let $Q_Jx=x\mathbf 1_{(2^{-J},1]}$ be the restriction of $x$ to $I_1\cup\cdots\cup I_J$, and put $R_J(x)=\|x-Q_Jx\|$. Every $x\in K$ satisfies $x\mathbf 1_{I_j}=x_{j,u_j}$ and $F(x)_j=e^{-\alpha j}u_j$ for each $j$, where $u_j=0$ unless $x\in K_j$. Hence, by \eqref{eq:pulse-distances}, for $x_1,x_2\in K$ and $j\le J$,
\[
 \|(x_1-x_2)\mathbf 1_{I_j}\|^2=j^{-2s}e^{\alpha j}\,|F(x_1)_j-F(x_2)_j|\le e^{\alpha J}\,|F(x_1)_j-F(x_2)_j| .
\]
For $x\in K$ the vector $F(x)$ has at most one nonzero coordinate. Thus $F(x_1)-F(x_2)$ has at most two, and its $\ell^1$ norm is at most $\sqrt2\,\|F(x_1)-F(x_2)\|$. Summing over $j\le J$ gives $\|Q_J(x_1-x_2)\|\le2^{1/4}e^{\alpha J/2}\|F(x_1)-F(x_2)\|^{1/2}$, and the triangle inequality yields
\begin{equation}\label{eq:pulse-cutoff}
 \|x_1-x_2\|\le2^{1/4}e^{\alpha J/2}\|F(x_1)-F(x_2)\|^{1/2}+R_J(x_1)+R_J(x_2),\qquad x_1,x_2\in K .
\end{equation}
Moreover, $R_J$ vanishes on $A_J$. If $x\in K_n$ with $n>J$, then $R_J(x)=\|x\|\le n^{-s}$, so $R_J(x)\le(J+1)^{-s}$ for every $x\in K$.

\emph{Part (a).} Let $0<t\le e^{-2\alpha}$ and take $J=\lfloor\log(1/t)/(2\alpha)\rfloor\ge1$ in \eqref{eq:pulse-cutoff}. Then $e^{\alpha J/2}\le t^{-1/4}$ and $J+1>\log(1/t)/(2\alpha)$. Since $t^{1/4}[\log(1/t)]^s\le(4s/e)^s$ for $0<t<1$, we obtain
\[
 \omega_K(t)\le2^{1/4}t^{1/4}+2(2\alpha)^s[\log(1/t)]^{-s}\le\bigl(2^{1/4}(4s/e)^s+2(2\alpha)^s\bigr)[\log(1/t)]^{-s}.
\]
For the lower bound, let $0<t\le e^{-\alpha}$ and $n=\lceil\alpha^{-1}\log(1/t)\rceil$, so that $n\le2\alpha^{-1}\log(1/t)$. The pair $0,x_{n,1}\in K$ has data distance $e^{-\alpha n}\le t$, hence
\[
 \omega_K(t)\ge\|x_{n,1}\|=n^{-s}\ge(\alpha/2)^s[\log(1/t)]^{-s}.
\]
Thus (a) holds with $t_0=e^{-2\alpha}$.

\emph{Part (b).} Let $\varphi(t)=t^\theta$ with $\theta\in(1/2,1]$, let $A\subseteq K$ be $\varphi$-stable, and fix $L>0$ such that $\|x_1-x_2\|\le L\|F(x_1)-F(x_2)\|^\theta$ for all $x_1,x_2\in A$. If $x_{n,u}$ and $x_{n,v}$ are distinct points of $A\cap K_n$, then \eqref{eq:pulse-distances} gives $n^{-s}|u-v|^{1/2}\le Le^{-\alpha n\theta}|u-v|^\theta$, that is,
\[
 |u-v|\ge\bigl(n^{-s}e^{\alpha n\theta}/L\bigr)^{1/(\theta-1/2)}>0 .
\]
This is the mechanism described after the proposition, with $p=2$. The parameters of the points of $A\cap K_n$ are separated by a positive distance, so $A\cap K_n$ is finite, and $A=\bigcup_n(A\cap K_n)$ is countable. An atomless law $\mu$ gives probability zero to countable sets, and hence to every Borel $\varphi$-stable set. Let $0\le\eta<1$. Every Borel set $B$ with $\mu(B)\ge1-\eta>0$ then fails to be $\varphi$-stable, that is, $L^\varphi(B)=\infty$, and therefore $L^\varphi_{\mu,\eta}=\infty$. Admissible populations are atomless, which gives the last assertion, the case $\theta=1$ being the Lipschitz one.

\emph{Part (c).} The set $A_J$ is a finite union of compact arcs, hence compact. Since $R_J=0$ on $A_J$, \eqref{eq:pulse-cutoff} gives $L^\varphi(A_J)\le2^{1/4}e^{\alpha J/2}$. The sets $A_J$ increase to $K$, so $\mu(A_J)\to1$ for every Borel probability measure $\mu$ on $K$. Given $\eta\in(0,1)$, some $A_J$ therefore satisfies $\mu(A_J)\ge1-\eta$, and $L^\varphi_{\mu,\eta}\le L^\varphi(A_J)<\infty$.

Now let $\mu$ be the law of $x_{N,U}$. Then $\mu=\sum_{n\ge1}p_n\nu_n$, where $p_n=\mathbb P(N=n)=(1-e^{-\beta})e^{-\beta(n-1)}>0$ and $\nu_n$ is the image of the uniform law on $[0,1]$ under the homeomorphism $u\mapsto x_{n,u}$ of $[0,1]$ onto $K_n$. Hence $\nu_n$ is atomless and $\operatorname{supp}\nu_n=K_n$. By \eqref{eq:mixture}, $\mu$ is atomless and $\operatorname{supp}\mu=\overline{\bigcup_nK_n}=K$, so $\mu$ is admissible. Finally, let $0<\eta<1$ and $J=\lceil\beta^{-1}\log(1/\eta)\rceil\ge1$. Then $\mu(A_J)\ge\mathbb P(N\le J)=1-e^{-\beta J}\ge1-\eta$, so
\[
 L^\varphi_{\mu,\eta}\le L^\varphi(A_J)\le2^{1/4}e^{\alpha J/2}\le2^{1/4}e^{\alpha/2}\eta^{-\alpha/(2\beta)} .\qedhere
\]
\end{proof}

\subsection{The diagonal model}\label{sec:diagonal-proof}
On the first $m$ coordinates, the largest amplification factor of the inverse is $e^{\alpha m}$. To show that the same factor is necessary on every subset of positive $m$-dimensional volume, it suffices to find two points that differ only in coordinate $m$.

\begin{lemma}[Coordinate sections]\label{lem:fibre}
If a Borel set $E\subseteq\mathbb R^m$ has positive Lebesgue measure, then for each $j\in\{1,\ldots,m\}$ there are distinct $x_1,x_2\in E$ with $x_1-x_2\in\mathbb R e_j$.
\end{lemma}
\begin{proof}
For $m=1$ the assertion follows from positive measure. For $m>1$, Fubini's theorem gives a line parallel to $e_j$ on which the section has positive one-dimensional measure. That section contains two distinct points.
\end{proof}

\begin{proof}[Proof of Theorem~\ref{thm:24}]
Let $P_n$ be projection onto $\operatorname{span}\{e_1,\ldots,e_n\}$ and $P_{>n}=I-P_n$. Inverting the first $n$ coordinates of $T_\alpha$ costs at most $e^{\alpha n}$, so for $x_1,x_2\in\ell^2$ the triangle inequality gives
\begin{equation}\label{eq:spectral-cutoff}
 \|x_1-x_2\|\leq e^{\alpha n}\|T_\alpha(x_1-x_2)\|+\|P_{>n}x_1\|+\|P_{>n}x_2\|.
\end{equation}

\emph{Part (a).} On $E_s$ the defining ellipsoid bound gives $\|P_{>n}x\|\le (n+1)^{-s}$. For a pair with data distance at most $t$, choose $n=\lfloor\log(1/t)/(2\alpha)\rfloor$ in \eqref{eq:spectral-cutoff}. For small $t$ this yields
\[
 \omega_{E_s}(t)\le \sqrt{t}+2(n+1)^{-s}
 \le C[\log(1/t)]^{-s}.
\]

For the lower bound fix a nonempty relatively open $V\subseteq E_s$. Radial contractions converge to the identity in $\ell^2$, so $V$ contains a point $x_1$ with $\rho=1-\|x_1\|_s>0$. Given $0<t\le e^{-\alpha}$, take
\[
 n=\bigl\lceil\alpha^{-1}\log(1/t)\bigr\rceil,\qquad
 x_2=x_1+\rho n^{-s}e_n .
\]
Then $\|x_2\|_s\le1$, and $x_2\to x_1$ in $\ell^2$ as $t\downarrow0$, so $x_2\in V$ for all sufficiently small $t$. Since $\rho\le1$, the data distance is $\rho n^{-s}e^{-\alpha n}\le t$. This pair therefore enters the supremum defining $\omega_V(t)$ and gives
\[
 \omega_V(t)\ge\|x_2-x_1\|=\rho n^{-s}
 \ge \rho(\alpha/2)^s[\log(1/t)]^{-s},
\]
where $n\le 2\alpha^{-1}\log(1/t)$. By Lemma~\ref{lem:22}(a), the closure of a H\"older-stable subset of $E_s$ has the same H\"older bound. It therefore cannot contain a nonempty relatively open set $V$, by the logarithmic lower bound just proved.

For $V=E_s$ the choice $x_1=0$ gives the pair $0,n^{-s}e_n$ and $\rho=1$. For any full-measure Borel set $A$ of a full-support law and $0<\lambda<1$, contracting pairs in $E_s$ towards $0$ by $\lambda$ scales both distances by $\lambda$, so Lemma~\ref{lem:22}(b) gives $\omega_A(t)\ge\omega_{E_s}(\lambda t)\ge\lambda\omega_{E_s}(t)$; letting $\lambda\uparrow1$ yields $\omega_A(t)=\omega_{E_s}(t)$ for all $t>0$.

\emph{Part (b).} The law $\nu_m$ is atomless and has support $E_{s,m}$, since every relative neighbourhood in this ellipsoid has positive $m$-dimensional volume. Since $P_m x\in E_{s,m}$ converges to $x$ for every $x\in E_s$, \eqref{eq:mixture} gives admissibility. For $x_1,x_2\in E_{s,m}$ both tails in \eqref{eq:spectral-cutoff} vanish when $n=m$, giving $L(E_{s,m})\le e^{\alpha m}$. Each $\nu_m$-positive Borel subset contains a pair differing only in coordinate $m$ by Lemma~\ref{lem:fibre}, for which the ratio is exactly $e^{\alpha m}$. Let $J=\lceil\beta^{-1}\log(1/\eta)\rceil$, the least $j\ge1$ with $\mathbb P(M>j)=e^{-\beta j}\le\eta$. For $m>J$ the set $E_{s,J}$ lies in a proper subspace of $\operatorname{span}\{e_1,\ldots,e_m\}$ and is therefore $\nu_m$-null, so $\mu_\beta(E_{s,J})=\mathbb P(M\le J)=1-e^{-\beta J}\ge1-\eta$ and $L_{\mu_\beta,\eta}\le L(E_{s,J})\le e^{\alpha J}$. Conversely, let $A\subseteq E_s$ be Borel with $\mu_\beta(A)\ge1-\eta$. By the choice of $J$ we have $e^{-\beta(J-1)}>\eta$, so the components of index $m<J$ have total weight $\mathbb P(M<J)=1-e^{-\beta(J-1)}<1-\eta$. Hence $\nu_m(A)>0$ for some $m\ge J$, and $B=A\cap E_{s,m}$ satisfies $\nu_m(B)=\nu_m(A)>0$. As $B$ contains a pair with ratio $e^{\alpha m}$, we get $L(A)\ge L(B)\ge e^{\alpha m}\ge e^{\alpha J}$, and taking the infimum over $A$ gives
\[
 L_{\mu_\beta,\eta}=L(E_{s,J})=e^{\alpha J}\le e^\alpha\eta^{-\alpha/\beta}.
\]

The upper bound on $\omega_{\mu_\beta,\eta}(t)$ follows by retaining $E_{s,J}$. For the lower bound, fix $p=1-\eta$ and choose $m_0$ so that $\mathbb P(M>m_0)<p/2$. For any Borel $A$ of mass at least $p$ there is some $m\leq m_0$ with $\nu_m(A)\geq p/2$, since the components of index at most $m_0$ contribute more than $p/2$ to $\mu_\beta(A)$. For $0<t<1$ the bounded ellipsoid $E_{s,m}$ can be covered by at most $C_m t^{-m}$ cubes of diameter at most $t$. One cube therefore meets $A\cap E_{s,m}$ in a set $B$ of $m$-dimensional volume at least $c_{m,p}t^m$. As a set of diameter $d$ lies in a ball of radius $d$, $\operatorname{diam} B\geq c'_{m,p}t$. All pairs in $B$ have data distance at most $t$, since $\|T_\alpha\|\leq1$. Taking the minimum of $c'_{m,p}$ over $1\leq m\leq m_0$ gives $\omega_A(t)\geq c_\eta t$ uniformly over the sets in the infimum defining $\omega_{\mu_\beta,\eta}$.
\end{proof}

For the Gaussian population, a block of high coordinates gives the lower bound; since its norm is unbounded, we first restrict the block to a ball retaining most of the mass. The upper bound controls all coordinate tails on one compact set.

\begin{proof}[Proof of Proposition~\ref{prop:A1}]
Since $\sum_j\sigma_j^2<\infty$, the series defines an $\ell^2$-valued Gaussian random variable. Its Cameron--Martin space contains the finitely supported sequences, so its support is $\ell^2$~\cite[Chapter~3]{Bogachev1998}. Its first coordinate is atomless, which proves admissibility. Since $\omega_{\ell^2}(t)=\infty$ for all $t>0$, Lemma~\ref{lem:22}(b) gives the assertion at full probability.

Let $p=1-\eta$ and let $A$ be a Borel set of mass at least $p$. For $I=\{n+1,\ldots,2n\}$ write $P_I$ for the projection onto the block. We have $\mathbb E\|P_I\xi\|^2\le c_2^2 n^{-2r}$. Put $R=2c_2/\sqrt p$. By Markov's inequality, $A\cap\{\|P_I x\|\le R n^{-r}\}$ has mass at least $3p/4$. By independence and Fubini's theorem, fixing the coordinates outside $I$ yields a section $E\subseteq\{\|P_I x\|\le R n^{-r}\}$ of $A$ with Gaussian block probability $q\ge 3p/4\ge p/2$. For any $a\in E$, the interval $|z_j-a_j|<q\sigma_j/2$ has probability at most $q/\sqrt{2\pi}<q/2$ under the $j$th marginal. Conditional on $E$, its complement therefore has probability at least $1/2$. Summing the resulting squared distances gives
\[
 \mathbb E\bigl[\|P_I\xi-a\|^2\mid P_I\xi\in E\bigr]
 \ge \frac{q^2}{8}\sum_{j\in I}\sigma_j^2
 \ge c p^2 n^{-2r}.
\]
Thus $A$ contains two points differing only on $I$, at distance at least $c' p n^{-r}$. Their data distance is at most $2R n^{-r}e^{-\alpha n}$. Take $n=\lceil(2/\alpha)\log(1/t)\rceil$. For $t<\min\{e^{-1},(4c_2)^{-1}\}\sqrt p$ the data distance is at most $2Rt^2\le t$, and $n\le (1+2/\alpha)\log(1/t)$. This proves the claimed lower bound uniformly in $A$. At any fixed positive mass it rules out every H\"older estimate.

For the upper bound put $u=4\log(2\sqrt2/\eta)$ and retain the set
\[
 K_u=\left\{x\in\ell^2:\sum_{j=1}^N(x_j/\sigma_j)^2\le Nu
                 \text{ for every }N\ge1\right\}.
\]
Since $\mathbb E e^{Z_j^2/4}=\sqrt2$, independence and the exponential Markov inequality give
\[
 \mu_G(K_u^c)\le\sum_{N\ge1}(\sqrt2\,e^{-u/4})^N
 =\frac{\eta}{2-\eta}\le\eta.
\]
For $x\in K_u$ and $n\ge1$, summing the squared tails over the blocks $2^l n<j\le2^{l+1}n$ yields
\[
 \|P_{>n}x\|^2\le c_2^2\sum_{l\ge0}(2^ln)^{-2k}(2^{l+1}n)u
 \le C u n^{-2r}.
\]
Together with $|x_1|\le\sigma_1\sqrt u$, this shows that $K_u$ is bounded with uniformly vanishing tails. It is also closed, so it is compact in $\ell^2$. By \eqref{eq:spectral-cutoff},
$\omega_{K_u}(t)\le e^{\alpha n}t+2\sqrt{Cu}\,n^{-r}$.
With $n=\lfloor(2\alpha)^{-1}\log(1/t)\rfloor$, the first term is at most $\sqrt t$ and the second is at most $C'\sqrt u\,[\log(1/t)]^{-r}$ for all sufficiently small $t$, independently of $u$. Decreasing $c_*$ if necessary proves the stated upper bound.
\end{proof}

\subsection{The Calder\'on problem}\label{sec:pdeproof}
We first prove Theorem~\ref{thm:25}, whose part~(b) rests on the Liouville transform and the Fourier estimate of~\cite{AlbertiSantacesaria2019}, next establish Proposition~\ref{prop:gauss-pde} and Remark~\ref{rem:nowhere-dense} by interior differentiation, and conclude with Theorem~\ref{thm:calderon-linfty} and Remark~\ref{rem:calderon-linfty-3d}.

\subsubsection{The class \texorpdfstring{$\Gamma_r$}{Gamma-r} and the Liouville transform}
For the proofs write
\[
 U_r=\{u\in H^s_0(D):\|u\|_{H^s}\le r\},\qquad
 \Phi:U_r\to\Gamma_r,\qquad \Phi(u)=e^{2u}.
\]
For $u\in U_r$ set $q(u)=e^{-u}\Delta e^u=\Delta u+|\nabla u|^2$.
For $q\in L^\infty(\Omega)$ such that $0$ is not a Dirichlet eigenvalue of $-\Delta+q$, its Dirichlet-to-Neumann map is defined by
\[
 \langle\Lambda_q f,g\rangle
 =\int_\Omega(\nabla w_f\cdot\nabla v+qw_fv)\,dx,
\]
where $(-\Delta+q)w_f=0$ in $\Omega$, $w_f|_{\partial\Omega}=f$, and $v\in H^1(\Omega)$ has trace $g$. To distinguish this map from the conductivity map $\Lambda_\gamma$ of Section~\ref{sec:calderon}, we use the subscripts $q$, $q_i$, and $q(u)$ only for potentials; every other subscript of $\Lambda$ denotes a conductivity.

\begin{lemma}\label{lem:pde}
There are $\lambda\ge1$ and $C>0$, depending only on $d,\Omega,D,s,r$, such that the following hold for $u,u_1,u_2\in U_r$, $\gamma=e^{2u}$, and $\gamma_i=e^{2u_i}$.
\begin{enumerate}
\item[(a)] $\|u\|_{C^2(\overline\Omega)}\le C$ and $\lambda^{-1}\le\gamma\le\lambda$.
\item[(b)] $U_r$ is compact in $L^2(\Omega)$ and $\Phi:U_r\to\Gamma_r$ is a homeomorphism for the $L^2$ topologies. The $L^2$ and $L^\infty$ distances induce the same topology on $U_r$ and on $\Gamma_r$. In particular, $\Gamma_r$ is compact in both distances.
\item[(c)] $\|\Lambda_{\gamma_1}-\Lambda_{\gamma_2}\|_*\le C\|\gamma_1-\gamma_2\|_{L^\infty}$. Thus $\gamma\mapsto\Lambda_\gamma$ is Lipschitz continuous on $\Gamma_r$ in the $L^\infty$ distance and, by part~(b), continuous in the $L^2$ distance.
\item[(d)] $q(u)$ is supported in $\overline D$ and $\|q(u)\|_{L^\infty}\le C$. Zero is not a Dirichlet eigenvalue of $-\Delta+q(u)$ in $\Omega$, $\Lambda_\gamma=\Lambda_{q(u)}$, and
\[
 \|\gamma_1-\gamma_2\|_{L^2(\Omega)}
 \le C\|q(u_1)-q(u_2)\|_{L^2(\Omega)}.
\]
\end{enumerate}
\end{lemma}
\begin{proof}
(a) The Sobolev embedding for $s>2+d/2$ gives $\|u\|_{C^2}\le Cr$, hence ellipticity with $\lambda=e^{2Cr}$.

(b) The closed ball $U_r$ is weakly compact in $H^s_0(D)$, whose embedding into $L^2(D)$ is compact. For $d/2<s'<s$, Sobolev embedding and interpolation give
$\|v\|_{L^\infty}\le C\|v\|_{L^2}^{1-s'/s}\|v\|_{H^s}^{s'/s}$. Apply this to $v=u_1-u_2$, with $\|v\|_{H^s}\le2r$. On this ball the mean value theorem gives the pointwise bounds
\begin{equation}\label{eq:pde-exp}
 2\lambda^{-1}|u_1-u_2|\le |\gamma_1-\gamma_2|\le2\lambda|u_1-u_2|,
\end{equation}
so the same interpolation bound, up to a constant, holds for conductivity differences. Together with $\|v\|_{L^2}\le |\Omega|^{1/2}\|v\|_{L^\infty}$, this proves (b).

(c) For $f,g\in H^{1/2}(\partial\Omega)$ let $v_1,v_2$ solve the conductivity equations for $\gamma_1,\gamma_2$, with traces $f,g$, respectively. Symmetry of the Dirichlet-to-Neumann maps and their variational definition give Alessandrini's identity
\begin{equation}\label{eq:pde-aless}
 \langle(\Lambda_{\gamma_1}-\Lambda_{\gamma_2})f,g\rangle
 =\int_\Omega (\gamma_1-\gamma_2)\nabla v_1\cdot\nabla v_2\,dx.
\end{equation}
Uniform ellipticity bounds $\|v_1\|_{H^1}$ and $\|v_2\|_{H^1}$ by $C\|f\|_{H^{1/2}}$ and $C\|g\|_{H^{1/2}}$, respectively. The estimate follows. For continuity use (b) and \eqref{eq:pde-exp}.

(d) The formula for $q(u)$ gives the asserted support, and (a) gives the $L^\infty$ bound. The identity
\[
 \operatorname{div}(\gamma\nabla(e^{-u}w))=e^u(\Delta-q(u))w
\]
and $u=0$ near $\partial\Omega$ identify the two Dirichlet problems, including both their boundary traces and their boundary fluxes~\cite{SylvesterUhlmann1987}. Uniqueness for the conductivity equation gives the spectral assertion. Finally, put $a=e^{u_1+u_2}$ and $v=u_1-u_2\in H^1_0(\Omega)$. Then
\[
 \operatorname{div}(a\nabla v)
 =a\big(\Delta v+\nabla(u_1+u_2)\cdot\nabla v\big)
 =a(q(u_1)-q(u_2)).
\]
Testing with $v$, using $\lambda^{-1}\le a\le\lambda$ and Poincar\'e's inequality, gives $\|v\|_{L^2}\le C\|q(u_1)-q(u_2)\|_{L^2}$. Now apply \eqref{eq:pde-exp}.
\end{proof}

\subsubsection{Lipschitz stability for finite-dimensional models}
We recall the setting of~\cite{AlbertiSantacesaria2019}. After translating and rescaling we may take $\overline\Omega\subset(0,1)^d$. Extend potentials by zero to $\mathbb T^d=\mathbb R^d/\mathbb Z^d$, enumerate $\mathbb Z^d$ in nondecreasing order of $|k_l|$, and write
\[
 \mathcal Fq=(\widehat q(k_l))_{l\ge1},\qquad
 \widehat q(k)=\int_\Omega q(x)e^{-2\pi i k\cdot x}\,dx.
\]
Parseval's identity makes $\mathcal F:L^2(\Omega)\to\ell^2$ an isometry. Write $P_N$ for projection onto the first $N$ coordinates and $\tau_N(q)=\|(I-P_N)\mathcal Fq\|_{\ell^2}$. For a finite-dimensional real subspace $W\subset L^\infty(\Omega)$ let $P_W$ denote its $L^2$-orthogonal projection and put
\begin{equation}\label{eq:pde-cutoff}
 n(W)=\min\{N\ge1:\ \|(I-P_N)\mathcal F P_W\|_{L^2(\Omega)\to\ell^2}\le1/4\}.
\end{equation}
This is condition~(14) of~\cite{AlbertiSantacesaria2019}. The minimum is finite because $I-P_N$ tends strongly to zero and $\mathcal F P_W$ has finite rank. The cutoff is nondecreasing under inclusion, and $n(W)\ge\dim(W)/2$: if $2N<\dim(W)$, the real-linear map $P_N\mathcal F:W\to\mathbb C^N$ has a nonzero kernel, on which $\|(I-P_N)\mathcal Fw\|_{\ell^2}=\|w\|_{L^2}$.

\begin{lemma}[{\cite{AlbertiSantacesaria2019}}]\label{lem:fourier}
Let $R>0$ and $\vartheta>1/2$. Suppose $q_i\in L^\infty(\Omega)$, $\|q_i\|_{L^\infty}\le R$, and $0$ is not a Dirichlet eigenvalue of $-\Delta+q_i$ for $i=1,2$. Write $h=q_1-q_2$ and $\delta=\|\Lambda_{q_1}-\Lambda_{q_2}\|_*$. With $C$ depending only on $d,\Omega,R,\vartheta$, the following hold.
\begin{enumerate}
\item[(a)] For every $N\ge1$,
\[
 \|h\|_{L^2}\le Ce^{CN^\vartheta}\delta+2\tau_N(h).
\]
\item[(b)] If $q_1,q_2\in W$ for a finite-dimensional subspace $W\subset L^\infty(\Omega)$, then
\[
 \|q_1-q_2\|_{L^2}\le Ce^{C n(W)^\vartheta}\|\Lambda_{q_1}-\Lambda_{q_2}\|_* .
\]
\end{enumerate}
\end{lemma}
\begin{proof}
We use two maps from \cite[Section~2]{AlbertiSantacesaria2019}, where they are denoted by $U$ and $B$; here we write $\mathcal U$ and $\mathcal R$, since $U_r$ and $B_m$ have a different meaning in this paper. Let $q\in L^\infty(\Omega)$ with $\|q\|_{L^\infty}\le R$. For $l\ge1$, let $\psi_l=e^{\zeta_{1,l}\cdot x}(1+r_l)$ be the complex geometrical optics solution of $(-\Delta+q)\psi_l=0$ in $\mathbb R^d$ (with $q$ extended by zero) constructed there: the remainder $r_l$ depends on $q$, and the complex frequencies $\zeta_{1,l},\zeta_{2,l}\in\mathbb C^d$ are fixed in terms of $d$, $R$, and $\vartheta$ and satisfy $\zeta_{1,l}+\zeta_{2,l}=-2\pi ik_l$. Then $\mathcal U(q)$ is the sequence with entries \cite[(10)]{AlbertiSantacesaria2019}
\[
 \mathcal U(q)_l=\int_\Omega q\,e^{\zeta_{2,l}\cdot x}\psi_l\,dx
 =\widehat q(k_l)+\int_\Omega q\,e^{-2\pi ik_l\cdot x}r_l\,dx,\qquad l\ge1,
\]
and $\mathcal R(q)$ is the sequence of the last integrals, so that $\mathcal U=\mathcal F+\mathcal R$. In the proof of \cite[Theorem~2]{AlbertiSantacesaria2019}, the first $N$ components of $\mathcal U(q_1)-\mathcal U(q_2)$ are obtained by testing the difference of Dirichlet-to-Neumann maps against complex geometrical optics traces. The $l$-th traces have $H^{1/2}$ norm at most $Ce^{Cl^\vartheta}$, whence $\|P_N(\mathcal U(q_1)-\mathcal U(q_2))\|_{\ell^2}\le Ce^{CN^\vartheta}\delta$. By \cite[Lemma~1]{AlbertiSantacesaria2019}, $\|\mathcal R(q_1)-\mathcal R(q_2)\|_{\ell^2}\le\tfrac12\|h\|_{L^2}$. Splitting $\mathcal Fh$ at $N$ and using Parseval gives
\[
 \|h\|_{L^2}\le Ce^{CN^\vartheta}\delta+\tfrac12\|h\|_{L^2}+\tau_N(h).
\]
Since $\|h\|_{L^2}<\infty$, absorbing the middle term gives (a).

Since $h\in W$, definition~\eqref{eq:pde-cutoff} gives $\tau_{n(W)}(h)\le\tfrac14\|h\|_{L^2}$. Thus (a) at $N=n(W)$ gives
\[
 \|h\|_{L^2}\le Ce^{C n(W)^\vartheta}\delta+\tfrac12\|h\|_{L^2},
\]
and absorbing once more proves (b), the full-data consequence of \cite[Theorem~2]{AlbertiSantacesaria2019}.
\end{proof}

Part~(a) needs no finite-dimensional assumption. For identical data it gives $\|h\|_{L^2}\le2\tau_N(h)$ for every $N$, and the right-hand side tends to zero.

\begin{corollary}\label{cor:inj}
The map $\gamma\mapsto\Lambda_\gamma$ is injective on $\Gamma_r$.
\end{corollary}
\begin{proof}
If $\Lambda_{\gamma_1}=\Lambda_{\gamma_2}$, Lemma~\ref{lem:pde}(d) gives $\Lambda_{q(u_1)}=\Lambda_{q(u_2)}$. In Lemma~\ref{lem:fourier}(a), $\delta=0$ and $\tau_N(q(u_1)-q(u_2))\to0$, so $q(u_1)=q(u_2)$. Lemma~\ref{lem:pde}(d) then gives $\gamma_1=\gamma_2$. Uniqueness also follows from~\cite{SylvesterUhlmann1987}.
\end{proof}

To apply the finite-dimensional bound, we choose coordinates for the log-conductivity. Although $q(u)$ is quadratic in $u$, its values on any fixed finite-dimensional model lie in a finite-dimensional space of potentials.

By separability and the definition of $H^s_0(D)$, some countable family in $C_c^\infty(D)$ is dense in $H^s_0(D)$. Gram--Schmidt gives the basis $(\phi_j)$ of Section~\ref{sec:calderon}, since each basis vector is a finite linear combination of test functions. Let
\[
 V_m=\operatorname{span}\{\phi_1,\ldots,\phi_m\},\qquad U_{r,m}=U_r\cap V_m,
 \qquad n_m=n(W_m),
\]
where
\[
 W_m=\operatorname{span}\bigl(\{\Delta\phi_j:j\le m\}
 \cup\{\nabla\phi_j\cdot\nabla\phi_k:j,k\le m\}\bigr).
\]
By orthonormality of the basis, $U_{r,m}=\{\sum_{j\le m}a_j\phi_j:|a|_2\le r\}$, so that $\Phi(U_{r,m})$ is the model $\Gamma_{r,m}$ of Section~\ref{sec:calderon}. The formula $q(u)=\Delta u+|\nabla u|^2$ gives $q(U_{r,m})\subset W_m$. If $\sum_{j\le m}c_j\Delta\phi_j=0$, then $\sum_{j\le m}c_j\phi_j$ is a compactly supported harmonic function, hence zero. Thus $\dim W_m\ge m$ and $n_m\ge m/2$. In particular $(n_m)$ is nondecreasing and tends to infinity.

\begin{lemma}\label{lem:model}
Set $\Theta_m=\sup_{0\ne v\in V_m}\|v\|_{L^\infty}/\|v\|_{L^2}$. There is a constant $C_*>0$, depending only on $d,\Omega,D,s,r$, such that the numbers $B_m=C_*\Theta_m e^{C_* n_m}$ are finite, nondecreasing, and tend to infinity, and
\[
 \|\gamma_1-\gamma_2\|_{L^\infty(\Omega)}
 \le B_m\|\Lambda_{\gamma_1}-\Lambda_{\gamma_2}\|_*,
 \qquad \gamma_1,\gamma_2\in\Gamma_{r,m}.
\]
\end{lemma}
\begin{proof}
Write $\gamma_i=\Phi(u_i)$ with $u_1,u_2\in U_{r,m}$, so that $u_1-u_2$ belongs to $V_m$. Finite dimensionality gives $\Theta_m<\infty$ and \eqref{eq:pde-exp} yields
\[
 \|\gamma_1-\gamma_2\|_{L^\infty}
 \le 2\lambda\Theta_m\|u_1-u_2\|_{L^2}
 \le \lambda^2\Theta_m\|\gamma_1-\gamma_2\|_{L^2}.
\]
By Lemma~\ref{lem:pde}(d) the last $L^2$ norm is bounded by $C\|q(u_1)-q(u_2)\|_{L^2}$. Apply Lemma~\ref{lem:fourier}(b) on $W_m$ with $\vartheta=1$ and use $\Lambda_{q(u_i)}=\Lambda_{\gamma_i}$. Finally $\Theta_m\ge\Theta_1>0$ is nondecreasing by nesting, and $n_m\uparrow\infty$.
\end{proof}

\subsubsection{Logarithmic stability on \texorpdfstring{$\Gamma_r$}{Gamma-r}}
On the whole class, the logarithmic upper bound is Alessandrini's theorem, and a lower bound of the same type follows from Mandache's instability theorem. Recall that $\omega_{\Gamma_r}$ is the modulus \eqref{e21} for the $L^\infty(\Omega)$ distance.

\begin{proposition}[Logarithmic baseline]\label{prop:baseline}
There exist $c,C>0$, $0<t_0<1$, and $0<\nu<1$ such that the following hold for $0<t<t_0$.
\begin{enumerate}
\item[(a)] $\omega_{\Gamma_r}(t)\le C(\log(1/t))^{-\nu}$.
\item[(b)] $\omega_{\Gamma_r}(t)\ge c(\log(1/t))^{-(2d-1)\lceil s\rceil/d}$.
\end{enumerate}
\end{proposition}

Part~(a) is Alessandrini's stability estimate~\cite{Alessandrini1988}; logarithmic upper bounds with exponents growing linearly with the regularity are available in related settings~\cite{IsaevNovikov2012,Novikov2011,Santacesaria2013}. Part~(b) follows from Mandache's instability estimate~\cite{Mandache2001} for conductivities with $m=\lceil s\rceil$ bounded derivatives, whose exponent is $(2d-1)m/d$; compare the general entropy mechanism of~\cite{KochRulandSalo2021} and the covering estimates of~\cite{Rondi2006,SarieddineJimenez2026}.

\begin{proof}[Proof of Proposition~\ref{prop:baseline}(a)]
Since $s>d/2$, the space $H^s(\mathbb R^d)$ is an algebra, so the exponential series bounds $e^{2u}-1$ in $H^s(\mathbb R^d)$ uniformly in $u\in U_r$. Hence $\Gamma_r$ is bounded in $H^s(\Omega)$, and it is uniformly elliptic by Lemma~\ref{lem:pde}(a). Since $d\ge3$, $\partial\Omega$ is smooth, and $s>d/2+2$, part~(a) follows from \cite[Theorem~1]{Alessandrini1988}.
\end{proof}

For part~(b) we place Mandache's pairs of conductivities in a ball contained in $D$ and compare the Dirichlet-to-Neumann maps on this ball and on $\Omega$.

\begin{proof}[Proof of Proposition~\ref{prop:baseline}(b)]
Let $m=\lceil s\rceil$, so that $m\ge2$. Fix a ball compactly contained in $D$. After translating and rescaling, this is the unit ball centred at the origin, which we denote by $\mathbb B_1$, and we write $\mathbb B_{1/2}$ for the concentric ball of radius $1/2$. This change of variables only affects constants. For a conductivity $\gamma$ on $\mathbb B_1$, we write $\Lambda_\gamma^{\mathbb B_1}$ for its Dirichlet-to-Neumann map on $\mathbb B_1$, defined as in Section~\ref{sec:calderon} with $\Omega$ replaced by $\mathbb B_1$, and we denote the operator norm of $\mathcal L(H^{1/2}(\partial\mathbb B_1),H^{-1/2}(\partial\mathbb B_1))$ again by $\|\cdot\|_*$.

Let $\beta\in(0,1/2]$, to be chosen below. By \cite[Corollary~1 and Remark~2]{Mandache2001}, there are $\varepsilon_0,c_0>0$, depending on $\beta$, such that for every $\varepsilon\in(0,\varepsilon_0)$ there exist conductivities $\gamma_1,\gamma_2$ on $\mathbb B_1$ with
\[
 \|\Lambda^{\mathbb B_1}_{\gamma_1}-\Lambda^{\mathbb B_1}_{\gamma_2}\|_*
 \le\exp\bigl(-c_0\,\varepsilon^{-d/((2d-1)m)}\bigr)
 \qquad\text{and}\qquad
 \|\gamma_1-\gamma_2\|_{L^\infty(\mathbb B_1)}\ge\varepsilon .
\]
By construction \cite[proof of Corollary~1]{Mandache2001}, each $\gamma_j-1$ is of class $C^m$, vanishes outside $\mathbb B_{1/2}$, and satisfies $\|\gamma_j-1\|_{C^m}\le\beta$. Extend $\gamma_j$ by one to $\Omega$.

Since $|\gamma_j-1|\le1/2$, the chain rule gives $\|u_j\|_{C^m}\le C\beta$ for $u_j=\tfrac12\log\gamma_j$, which vanishes outside $\mathbb B_{1/2}$. Hence $u_j\in H^s_0(D)$ and $\|u_j\|_{H^s}\le\|u_j\|_{H^m}\le C'\beta$. Choosing $\beta$ so small that $C'\beta\le r$, we obtain $u_j\in U_r$, that is, $\gamma_j\in\Gamma_r$.

To compare outer data, let $f,g\in H^{1/2}(\partial\Omega)$ and let $v_1,v_2$ solve the conductivity equations in $\Omega$ for $\gamma_1,\gamma_2$, with traces $f,g$, respectively. Since $\gamma_1=\gamma_2$ outside $\mathbb B_{1/2}$, applying \eqref{eq:pde-aless} on $\Omega$ and on $\mathbb B_1$ gives
\[
 \langle (\Lambda_{\gamma_1}-\Lambda_{\gamma_2})f,g\rangle
 =\langle(\Lambda_{\gamma_1}^{\mathbb B_1}-\Lambda_{\gamma_2}^{\mathbb B_1})
       (v_1|_{\partial \mathbb B_1}),v_2|_{\partial \mathbb B_1}\rangle .
\]
The trace theorem and the uniform energy bounds control the inner traces by $C\|f\|_{H^{1/2}(\partial\Omega)}$ and $C\|g\|_{H^{1/2}(\partial\Omega)}$, respectively. Hence
\[
 \|\Lambda_{\gamma_1}-\Lambda_{\gamma_2}\|_*
 \le C_1\|\Lambda^{\mathbb B_1}_{\gamma_1}-\Lambda^{\mathbb B_1}_{\gamma_2}\|_*
 \le C_1\exp\bigl(-c_0\,\varepsilon^{-d/((2d-1)m)}\bigr).
\]
For $t$ small, take $\varepsilon=(c_0^{-1}\log(C_1/t))^{-(2d-1)m/d}$, which is less than $\varepsilon_0$ and makes the right-hand side equal to $t$. The pair $\gamma_1,\gamma_2\in\Gamma_r$ then has data distance at most $t$, so
\[
 \omega_{\Gamma_r}(t)\ge\|\gamma_1-\gamma_2\|_{L^\infty(\Omega)}\ge\varepsilon
 \ge c(\log(1/t))^{-(2d-1)m/d}
\]
for all sufficiently small $t$.
\end{proof}

\subsubsection{Proof of Theorem~\ref{thm:25}}
We now have both deterministic ingredients. The logarithmic bounds transfer to sets of full probability by density. For positive exceptional probability we instead use the finite-dimensional constants $B_m$ to choose the distribution of the model index.

\begin{proof}
\emph{Part (a).} Proposition~\ref{prop:baseline} gives both bounds on $\Gamma_r$ for $0<t<t_0$. For any full-probability set $A$ under a full-support law, Lemma~\ref{lem:22}(b) and inclusion give $\omega_{\Gamma_r}(t/2)\le\omega_A(t)\le\omega_{\Gamma_r}(t)$. Replacing $t_0$ by $\min\{t_0,1/2\}$, we have $\log(2/t)\le2\log(1/t)$ for $0<t<t_0$, so both bounds hold uniformly in $A$ and the law.

\emph{Part (b).} Lemma~\ref{lem:model} gives nondecreasing bounds $B_m\to\infty$, so \eqref{e25} defines a probability law for $M$. The orthonormal basis identifies the Euclidean ball of radius $r$ in $\mathbb R^m$ isometrically with $U_{r,m}$ in its $H^s$ norm. Thus, conditional on $M=m$, the sampling formula of Section~\ref{sec:calderon} gives the pushforward under $\Phi$ of normalized Lebesgue measure on $U_{r,m}$. Each component is atomless and has support $\Gamma_{r,m}=\Phi(U_{r,m})$, a compact set of smooth conductivities. The union of the sets $\Gamma_{r,m}$ is dense in $\Gamma_r$, since the $H^s$-orthogonal projections of any $u\in U_r$ onto $V_m$ lie in $U_{r,m}$ and converge in $H^s$ to $u$. Positive mixing weights occur at unbounded indices, so nesting gives the same dense union along the positive weights. Hence, by \eqref{eq:mixture}, the mixture is admissible and concentrated on smooth conductivities.

The models $\Gamma_{r,m}$ are Lipschitz-stable in $L^\infty$ by Lemma~\ref{lem:model}. Let $J=J_\eta$ and $A_\eta=\Gamma_{r,J}$, as in Section~\ref{sec:calderon}. By Theorem~\ref{thm:31}, $\mu(\Gamma_{r,J})\ge1-\mathbb P(M>J)\ge1-\eta$. If $J=1$, then $B_J=B_1\le B_1\eta^{-\kappa}$. If $J\ge2$, minimality of $J$ and \eqref{e25} give $\eta<\mathbb P(M\ge J)=(B_1/B_J)^{1/\kappa}$, so again $B_J\le B_1\eta^{-\kappa}$. By Lemma~\ref{lem:model}, the Lipschitz constant of $\Gamma_{r,J}$ in $L^\infty$ is therefore at most $B_1\eta^{-\kappa}$. To see that $\Gamma_{r,J}$ has empty relative interior, fix $u\in U_{r,J}$. For $0<\varepsilon<1$ the convex combination
\[
 u_\varepsilon=(1-\varepsilon)u+\varepsilon r\phi_{J+1}
\]
belongs to the ball $U_r$ and lies outside $V_J$. As $\varepsilon\downarrow0$, $u_\varepsilon\to u$ in $H^s$, hence in $L^2$. The homeomorphism $\Phi$ of Lemma~\ref{lem:pde}(b) gives $\Phi(u_\varepsilon)\in\Gamma_r\setminus\Gamma_{r,J}$ tending to $\Phi(u)$. Thus $\Gamma_{r,J}$ is compact with empty interior in $\Gamma_r$, so it is nowhere dense.
\end{proof}

\subsubsection{Proof of Proposition~\ref{prop:gauss-pde} and Remark~\ref{rem:nowhere-dense}}\label{sec:pde-gauss-proof}
Write $H=H^s_0(D)$. To show that a centred Gaussian log-conductivity conditioned on the Sobolev ball $U_r=\{u\in H:\|u\|_H\le r\}$ assigns measure zero to every set that is Lipschitz-stable in $L^2$, we differentiate the Dirichlet-to-Neumann map along interior perturbations.

\begin{proof}[Proof of Proposition~\ref{prop:gauss-pde}]
The unconditioned Gaussian law has full support in $H$. Indeed, in an orthonormal covariance eigenbasis each finite coordinate block has a strictly positive Gaussian density, and the independent remainder has mean squared norm tending to zero. These two facts give positive probability to every open ball. In particular the conditioning event has positive probability. Every nonempty relatively open subset of $\Gamma_r$ contains $\Phi(u)$ with $\|u\|_H<r$, by scaling toward zero. Its preimage under $u\mapsto e^{2u}$ contains an $H$-open ball inside the constraint. This gives full support for $\mu$, and atomlessness follows from the continuity of the one-dimensional Gaussian marginals and the injectivity of $\Phi$.

Suppose that a Borel subset of $\Gamma_r$ that is Lipschitz-stable in $L^2$, with constant $L$, has positive $\mu$-measure. Its preimage $B\subseteq U_r$ has positive unconditioned Gaussian measure. Let $\mathcal H$ be the countable dense set of nonzero finite rational combinations of covariance eigenvectors. For each $h\in\mathcal H$, condition on all coordinates beyond a finite block containing $h$. The law of this block is equivalent to Lebesgue measure. Fubini's theorem on lines parallel to $h$ and the one-dimensional density theorem show that for almost every $u\in B$ there are $t_i\ne0$ tending to zero with $u+t_i h\in B$. By countability we can fix one $u\in B$ for which this holds for every $h\in\mathcal H$.

Write $\gamma=e^{2u}$, and for boundary trace $f$ let $v_f$ be the conductivity solution at $\gamma$. The derivative of the data map at $\gamma$, applied to a conductivity perturbation $k\in L^\infty(\Omega)$, satisfies~\cite[Section~5.1]{DeHoopQiuScherzer2012}
\[
 \langle D\Lambda_\gamma[k]f,g\rangle
 =\int_\Omega k\,\nabla v_f\cdot\nabla v_g\,dx .
\]
Indeed, if $\|k\|_\infty<\tfrac12\inf\gamma$ and $v_f^k$ is the solution at $\gamma+k$, the energy estimate for the difference equation gives
$\|\nabla(v_f^k-v_f)\|_{L^2}\le C_\gamma\|k\|_\infty\|f\|_{H^{1/2}}$. Inserting this in \eqref{eq:pde-aless} gives an $O_\gamma(\|k\|_\infty^2)$ remainder in operator norm. For each $h\in\mathcal H$, apply the pairwise Lipschitz inequality to $\Phi(u+t_i h)$ and $\Phi(u)$, divide by $|t_i|$ and pass to the limit, using $(e^{2(u+th)}-\gamma)/t\to2\gamma h$ in $L^\infty$. This gives
\[
 \|2\gamma h\|_{L^2}\le L\|D\Lambda_\gamma[2\gamma h]\|_* .
\]
Both sides are continuous in $h\in H$ by $H\hookrightarrow L^\infty$ and the energy estimate, so the inequality holds for all $h\in H$.

Fix a ball $\mathbb B_0\Subset D$. Since $\gamma$ is uniformly elliptic and $C^2$, interior elliptic regularity \cite{GilbargTrudinger2001} and the energy bound give $\|\nabla v_f\|_{L^\infty(\mathbb B_0)}\le C_{\gamma,\mathbb B_0}\|v_f\|_{H^1(\Omega)}\le C'_{\gamma,\mathbb B_0}\|f\|_{H^{1/2}}$. The derivative formula therefore bounds $\|D\Lambda_\gamma[2\gamma h]\|_*$ by $C\|h\|_{L^1}$ for $h\in C_c^\infty(\mathbb B_0)$. Take smooth $L^2$-normalized functions supported on shrinking balls in $\mathbb B_0$. Their $L^1$ norms tend to zero by Cauchy--Schwarz, while $\|2\gamma h\|_{L^2}\ge 2\inf\gamma>0$. This contradicts the preceding inequality.
\end{proof}

\begin{proof}[Proof of Remark~\ref{rem:nowhere-dense}]
Let $A\subseteq\Gamma_r$ be Lipschitz-stable in $L^2$, with constant $L<\infty$. The $L^2(\Omega)$ distance is continuous on $\Gamma_r\times\Gamma_r$, so, as in the proof of Lemma~\ref{lem:22}(a), the same estimate holds on the closure $\overline A$. If $\overline A$ contained a nonempty relatively open set $V\subseteq\Gamma_r$, scaling toward zero would yield $u\in U_r$ with $\|u\|_H<r$ and $\gamma=\Phi(u)\in V$. For any $h\in C_c^\infty(\mathbb B_0)$ with $\mathbb B_0\Subset D$, we would then have $u+th\in U_r$ and $\Phi(u+th)\in V\subseteq\overline A$ for all sufficiently small $t>0$. Dividing the pairwise Lipschitz bound by $t$ and letting $t\downarrow0$ yields $\|2\gamma h\|_{L^2}\le L\|D\Lambda_\gamma[2\gamma h]\|_*\le C\|h\|_{L^1}$, contradicting the shrinking-bump test at the end of the proof of Proposition~\ref{prop:gauss-pde}.
\end{proof}

\subsubsection{Proof of Theorem~\ref{thm:calderon-linfty} and Remark~\ref{rem:calderon-linfty-3d}}\label{sec:pde-linfty-proof}
We state the continuity and discontinuity lemmas in arbitrary dimension $d\ge2$ so that they also directly support Remark~\ref{rem:calderon-linfty-3d}. Throughout, $\Omega\subset\mathbb R^d$ ($d\ge2$) is a bounded smooth domain, $D\Subset\Omega$ is a nonempty open set, and $\lambda>1$.

\begin{lemma}[Polishness and $L^2$-continuity on $\mathcal A_\lambda(D)$]\label{lem:linfty-cont}
Equipped with the $L^2(\Omega)$ distance, $\mathcal A_\lambda(D)$ is a Polish metric space. Moreover, there exist $\alpha=\alpha(d,\lambda)\in(0,1]$ and $C=C(d,\Omega,D,\lambda)>0$ such that
\[
 \|\Lambda_{\gamma_1}-\Lambda_{\gamma_2}\|_*\le C\|\gamma_1-\gamma_2\|_{L^2(\Omega)}^\alpha,
 \qquad \gamma_1,\gamma_2\in\mathcal A_\lambda(D).
\]
In particular, $\gamma\mapsto\Lambda_\gamma$ is continuous from $(\mathcal A_\lambda(D),L^2(\Omega))$ to $\mathcal L(H^{1/2}(\partial\Omega),H^{-1/2}(\partial\Omega))$.
\end{lemma}
\begin{proof}
If $(\gamma_k)\subset\mathcal A_\lambda(D)$ converges in $L^2(\Omega)$ to $\gamma$, passing to an almost everywhere convergent subsequence preserves the pointwise bounds $\lambda^{-1}\le\gamma\le\lambda$ a.e.\ in $D$ and $\gamma=1$ a.e.\ in $\Omega\setminus D$. Thus $\mathcal A_\lambda(D)$ is closed in the separable Hilbert space $L^2(\Omega)$, hence Polish.

For any $\gamma\in\mathcal A_\lambda(D)$ and $f\in H^{1/2}(\partial\Omega)$, let $v_f\in H^1(\Omega)$ solve $\operatorname{div}(\gamma\nabla v_f)=0$ in $\Omega$ with trace $f$. Standard elliptic energy bounds give $\|\nabla v_f\|_{L^2(\Omega)}\le C(\Omega,\lambda)\|f\|_{H^{1/2}(\partial\Omega)}$. Because $D\Subset\Omega$ and $\lambda^{-1}\le\gamma\le\lambda$, Meyers' interior higher-integrability theorem \cite{Meyers1963} (see also \cite[Chapter~V]{Giaquinta1983}) provides an exponent $q=q(d,\lambda)>2$ and a constant $C_1=C_1(d,\Omega,D,\lambda)>0$ such that
\[
 \|\nabla v_f\|_{L^q(D)}\le C_1\|\nabla v_f\|_{L^2(\Omega)}\le C_2\|f\|_{H^{1/2}(\partial\Omega)}.
\]
Let $\gamma_1,\gamma_2\in\mathcal A_\lambda(D)$ and $f,g\in H^{1/2}(\partial\Omega)$, with corresponding solutions $v_1,v_2$. Since $\gamma_1-\gamma_2$ vanishes outside $D$, Alessandrini's identity~\eqref{eq:pde-aless} and H\"older's inequality with exponents $p=q/(q-2)\in(1,\infty)$ and $q/2$ give
\[
 \bigl|\langle(\Lambda_{\gamma_1}-\Lambda_{\gamma_2})f,g\rangle\bigr|
 =\left|\int_D(\gamma_1-\gamma_2)\nabla v_1\cdot\nabla v_2\,dx\right|
 \le \|\gamma_1-\gamma_2\|_{L^p(D)}\|\nabla v_1\|_{L^q(D)}\|\nabla v_2\|_{L^q(D)}.
\]
Taking the supremum over unit traces $f,g$ yields $\|\Lambda_{\gamma_1}-\Lambda_{\gamma_2}\|_*\le C_2^2\|\gamma_1-\gamma_2\|_{L^p(D)}$. Put $\alpha=\min\{1,2/p\}=\min\{1,2(q-2)/q\}\in(0,1]$. If $p>2$, using $|\gamma_1-\gamma_2|\le\lambda$ a.e.\ gives $\|\gamma_1-\gamma_2\|_{L^p(D)}\le\lambda^{1-2/p}\|\gamma_1-\gamma_2\|_{L^2(D)}^{2/p}$; if $p\le2$, H\"older's inequality gives $\|\gamma_1-\gamma_2\|_{L^p(D)}\le |D|^{1/p-1/2}\|\gamma_1-\gamma_2\|_{L^2(D)}$. This proves the claimed bound.
\end{proof}

\begin{lemma}[Everywhere discontinuity in $L^2$]\label{lem:linfty-disc}
For every nonempty relatively $L^2$-open subset $V\subseteq\mathcal A_\lambda(D)$, there exists $c_V>0$ such that $\omega_V(t)\ge c_V$ for all $t>0$.
\end{lemma}
\begin{proof}
Fix $\gamma_0\in V$ and $\varepsilon>0$ such that $\{\gamma\in\mathcal A_\lambda(D):\|\gamma-\gamma_0\|_{L^2(\Omega)}<\varepsilon\}\subseteq V$. Choose an open ball $\mathbb B_1\Subset D$ with $(\lambda-\lambda^{-1})|\mathbb B_1|^{1/2}<\varepsilon$, a concentric open ball $\mathbb B_\rho\Subset \mathbb B_1$, and an axis-aligned open cube $Q_0\Subset \mathbb B_\rho$. Pick $\chi\in C_c^\infty(\mathbb B_1)$ with $\chi\equiv1$ on $\mathbb B_\rho$.

For integer $n\ge1$ put $h_n=(2n)^{-1}e_1\in\mathbb R^d$, and take $n$ large enough that
\[
 |h_n|<\min\bigl\{\operatorname{dist}(Q_0,\partial \mathbb B_\rho),\ \operatorname{dist}(\mathbb B_\rho,\partial \mathbb B_1),\ (2\|\nabla\chi\|_{L^\infty})^{-1}\bigr\}.
\]
Define $\sigma_n,\widetilde\sigma_n\in\mathcal A_\lambda(D)$ by setting $\sigma_n=\widetilde\sigma_n=\gamma_0$ on $\Omega\setminus \mathbb B_1$,
\[
 \sigma_n(x)=\begin{cases}
  \lambda & \text{if }x\in Q_0\text{ and }\lfloor 2nx_1\rfloor\text{ is even},\\
  \lambda^{-1} & \text{if }x\in Q_0\text{ and }\lfloor 2nx_1\rfloor\text{ is odd},\\
  1 & \text{if }x\in \mathbb B_1\setminus Q_0,
 \end{cases}
\]
and $\widetilde\sigma_n(y)=\sigma_n(y-h_n)$ for $y\in Q_0+h_n$, while $\widetilde\sigma_n(y)=1$ for $y\in \mathbb B_1\setminus(Q_0+h_n)$. Both conductivities agree with $\gamma_0$ outside $\mathbb B_1$ and lie in $[\lambda^{-1},\lambda]$ on $\mathbb B_1$, so $\|\sigma_n-\gamma_0\|_{L^2(\Omega)}<\varepsilon$ and $\|\widetilde\sigma_n-\gamma_0\|_{L^2(\Omega)}<\varepsilon$, whence $\sigma_n,\widetilde\sigma_n\in V$. For $x\in Q_0\cap(Q_0+h_n)$, we have $\lfloor 2n(x_1-(2n)^{-1})\rfloor=\lfloor 2nx_1\rfloor-1$, so $|\widetilde\sigma_n(x)-\sigma_n(x)|=\lambda-\lambda^{-1}$. Since $|Q_0\cap(Q_0+h_n)|\to|Q_0|$ as $n\to\infty$, there exists $n_0$ such that
\[
 \|\widetilde\sigma_n-\sigma_n\|_{L^2(\Omega)}\ge\tfrac12(\lambda-\lambda^{-1})|Q_0|^{1/2}=:c_V>0
 \qquad\text{for all }n\ge n_0.
\]

To bound the boundary-data distance, define $\psi_n(x)=x+\chi(x)h_n$. Since $|\chi(x)-\chi(z)|\,|h_n|\le\tfrac12|x-z|$, we have $|\psi_n(x)-\psi_n(z)|\ge\tfrac12|x-z|$ on $\mathbb R^d$ and $\det D\psi_n(x)=1+h_n\cdot\nabla\chi(x)\ge\tfrac12$. As $\psi_n(x)=x$ outside the compact set $\operatorname{supp}\chi\subset \mathbb B_1$, $\psi_n$ is a $C^\infty$ diffeomorphism of $\mathbb R^d$ onto itself that restricts to diffeomorphisms of $\Omega$ onto $\Omega$ and of $\mathbb B_1$ onto $\mathbb B_1$, equals the identity near $\partial\Omega$, and satisfies $\psi_n(x)=x+h_n$ on $\mathbb B_\rho$. Changing variables $y=\psi_n(x)$ in the variational definition of $\Lambda_{\widetilde\sigma_n}$ shows that $\Lambda_{\widetilde\sigma_n}=\Lambda_{A_n}$. Here, for a symmetric and uniformly elliptic matrix conductivity $A\in L^\infty(\Omega;\mathbb R^{d\times d})$, the map $\Lambda_A$ is defined as in Section~\ref{sec:calderon} with $\gamma\nabla u_f$ replaced by $A\nabla u_f$, and $A_n$ is given by
\[
 A_n(x)=\widetilde\sigma_n(\psi_n(x))\,(\det D\psi_n(x))\,(D\psi_n(x))^{-1}(D\psi_n(x))^{-T}.
\]
We evaluate $A_n$ on the three regions of $\Omega$:
\begin{itemize}
\item On $\Omega\setminus \mathbb B_1$, $\psi_n(x)=x$, $D\psi_n=I$, and $\widetilde\sigma_n=\sigma_n=\gamma_0$, so $A_n=\sigma_n I$.
\item On $\mathbb B_\rho$, $\psi_n(x)=x+h_n$, $D\psi_n=I$, and $\det D\psi_n=1$. Since $\mathbb B_\rho+h_n\subset \mathbb B_1$, we have $x+h_n\in Q_0+h_n$ if and only if $x\in Q_0$, so $\widetilde\sigma_n(x+h_n)=\sigma_n(x)$ and again $A_n=\sigma_n I$.
\item On $\mathbb B_1\setminus \mathbb B_\rho$, bijectivity of $\psi_n$ on $\mathbb B_1$ gives $\psi_n(x)\in \mathbb B_1\setminus(\mathbb B_\rho+h_n)\subseteq \mathbb B_1\setminus(Q_0+h_n)$, so $\widetilde\sigma_n(\psi_n(x))=1=\sigma_n(x)$. Since $\|D\psi_n-I\|_{L^\infty(\Omega)}=O(|h_n|)=O(1/n)$, the matrices $A_n$ are uniformly elliptic for all sufficiently large $n$ and satisfy $\|A_n-I\|_{L^\infty(\mathbb B_1\setminus \mathbb B_\rho)}\le C/n$.
\end{itemize}
By Alessandrini's identity for the symmetric uniformly elliptic conductivities $A_n$ and $\sigma_n I$, for all $f,g\in H^{1/2}(\partial\Omega)$ with corresponding solutions $v_1,v_2$,
\[
 \langle(\Lambda_{\widetilde\sigma_n}-\Lambda_{\sigma_n})f,g\rangle
 =\langle(\Lambda_{A_n}-\Lambda_{\sigma_n})f,g\rangle
 =\int_{\mathbb B_1\setminus \mathbb B_\rho}(A_n-I)\nabla v_1\cdot\nabla v_2\,dx.
\]
Uniform energy bounds $\|\nabla v_1\|_{L^2(\Omega)}\le C\|f\|_{H^{1/2}(\partial\Omega)}$ and $\|\nabla v_2\|_{L^2(\Omega)}\le C\|g\|_{H^{1/2}(\partial\Omega)}$ yield $\|\Lambda_{\widetilde\sigma_n}-\Lambda_{\sigma_n}\|_*\le C'/n$. Given any $t>0$, taking $n\ge n_0$ with $C'/n\le t$ shows that $\omega_V(t)\ge\|\widetilde\sigma_n-\sigma_n\|_{L^2(\Omega)}\ge c_V$.
\end{proof}

\begin{proof}[Proof of Theorem~\ref{thm:calderon-linfty}]
Continuity of $\gamma\mapsto\Lambda_\gamma$ on $(\mathcal A_\lambda(D),L^2(\Omega))$ follows from Lemma~\ref{lem:linfty-cont}, and global injectivity in $d=2$ is proved in~\cite{AstalaPaivarinta2006} for bounded simply connected domains.

\emph{Part (a).} The local lower bound $\omega_V(t)\ge c_V>0$ is Lemma~\ref{lem:linfty-disc}. If $A\subseteq\mathcal A_\lambda(D)$ and the inverse map $\Lambda_\gamma\mapsto\gamma$ is uniformly continuous on $\{\Lambda_\gamma:\gamma\in A\}$, then $\omega_A(t)\to0$ as $t\downarrow0$, and Lemma~\ref{lem:22}(b) implies $\omega_{\overline A}(t')\to0$ as $t'\downarrow0$. Hence $\overline A$ cannot contain any nonempty relatively $L^2$-open set $V$, so $A$ is nowhere dense. Taking $V=\mathcal A_\lambda(D)$ gives $\omega_{\mathcal A_\lambda(D)}(t)\ge c>0$ for all $t>0$, and Lemma~\ref{lem:22}(b) yields $\omega_A(t)\ge\omega_{\mathcal A_\lambda(D)}(t/2)\ge c$ for every $t>0$ and every full-probability Borel set $A$ under a full-support law.

\emph{Part (b).} For each $m\ge1$, partition the square $D$ (up to a null set of cell edges) into $N_m=4^m$ congruent open dyadic subsquares $C_{m,1},\ldots,C_{m,N_m}$ of side $2^{-m}$ times the side of $D$, and set
\[
 E_m=\left\{\mathbf 1_{\Omega\setminus D}+\sum_{j=1}^{N_m}c_j\mathbf 1_{C_{m,j}}:c_j\in[\lambda^{-1},\lambda]\right\}\subseteq\mathcal A_\lambda(D).
\]
Then $E_1\subseteq E_2\subseteq\cdots$, and each $E_m$ is homeomorphic to the compact cube $[\lambda^{-1},\lambda]^{N_m}$ in both $L^2(\Omega)$ and $L^\infty(\Omega)$. Let $\nu_m$ be the pushforward of normalized Lebesgue measure on $[\lambda^{-1},\lambda]^{N_m}$ to $E_m$; then $\nu_m$ is atomless with $\operatorname{supp}\nu_m=E_m$. To verify $L^2$-density of $\bigcup_{m\ge1}E_m$ in $\mathcal A_\lambda(D)$, let $P_m$ be the $L^2(D)$-orthogonal projection onto functions piecewise constant on $\{C_{m,j}\}$, given on each cell by its average. For $\gamma\in\mathcal A_\lambda(D)$, the cell averages lie in $[\lambda^{-1},\lambda]$, so $\gamma_m=\mathbf 1_{\Omega\setminus D}+P_m(\gamma|_D)\in E_m$. Because $C(\overline D)$ is dense in $L^2(D)$, $P_m\psi\to\psi$ uniformly (hence in $L^2(D)$) for every $\psi\in C(\overline D)$, and $\|P_m\|_{L^2(D)\to L^2(D)}=1$, it follows that $\|\gamma_m-\gamma\|_{L^2(\Omega)}=\|P_m(\gamma|_D)-\gamma|_D\|_{L^2(D)}\to0$.

At each fixed level $m$, the subdomains $\Omega\setminus\overline D,C_{m,1},\ldots,C_{m,N_m}$ form a finite Lipschitz partition of $\Omega$ with flat shared interfaces, and $E_m$ is a compact subset of the corresponding finite-dimensional space of piecewise constant conductivities. Let $H^{1/2}_\diamond(\partial\Omega)=\{f\in H^{1/2}(\partial\Omega):\int_{\partial\Omega}f=0\}$, $H^{-1/2}_\diamond(\partial\Omega)=\{g\in H^{-1/2}(\partial\Omega):\langle g,1\rangle=0\}$, and $L^2_\diamond(\partial\Omega)=\{f\in L^2(\partial\Omega):\int_{\partial\Omega}f=0\}$. On $\mathcal A_\lambda(D)$, uniform ellipticity and Poincar\'e's inequality imply that $\Lambda_\gamma:H^{1/2}_\diamond(\partial\Omega)\to H^{-1/2}_\diamond(\partial\Omega)$ is an isomorphism whose inverse, the Neumann-to-Dirichlet map $\mathcal N_\gamma$, satisfies $\|\mathcal N_\gamma\|_{\mathcal L(H^{-1/2}_\diamond,H^{1/2}_\diamond)}\le C(\Omega,\lambda)$. The identity $\mathcal N_{\gamma_1}-\mathcal N_{\gamma_2}=-\mathcal N_{\gamma_1}(\Lambda_{\gamma_1}-\Lambda_{\gamma_2})\mathcal N_{\gamma_2}$ yields $\|\mathcal N_{\gamma_1}-\mathcal N_{\gamma_2}\|_{\mathcal L(H^{-1/2}_\diamond,H^{1/2}_\diamond)}\le C(\Omega,\lambda)^2\|\Lambda_{\gamma_1}-\Lambda_{\gamma_2}\|_*$, which also dominates $\|\mathcal N_{\gamma_1}-\mathcal N_{\gamma_2}\|_{\mathcal L(L^2_\diamond(\partial\Omega))}$ via the continuous embeddings $L^2_\diamond(\partial\Omega)\hookrightarrow H^{-1/2}_\diamond(\partial\Omega)$ and $H^{1/2}_\diamond(\partial\Omega)\hookrightarrow L^2_\diamond(\partial\Omega)$. By the finite-dimensional piecewise-constant Lipschitz stability estimate of~\cite{Harrach2019} (see also~\cite{BerettaFrancini2011} directly for $\Lambda_\gamma$), there exists a finite constant $B_m>0$ such that
\begin{equation}\label{eq:dyadic-lip}
 \|\gamma_1-\gamma_2\|_{L^\infty(\Omega)}\le B_m\|\Lambda_{\gamma_1}-\Lambda_{\gamma_2}\|_*,\qquad \gamma_1,\gamma_2\in E_m.
\end{equation}
Replacing $B_m$ by $\max\{m,\max_{j\le m}B_j\}$ if necessary, we obtain $0<B_1\le B_2\le\cdots$ with $B_m\to\infty$. (In fact the optimal constants diverge automatically by part~(a) and Lemma~\ref{lem:22}(a), since $\overline{\bigcup_m E_m}=\mathcal A_\lambda(D)$.)

Define the mixture $\mu=\sum_{m\ge1}p_m\nu_m$ with tail probabilities $q_{m-1}=\sum_{j\ge m}p_j=(B_1/B_m)^{1/\kappa}$ for $m\ge1$, so that $p_m=q_{m-1}-q_m\ge0$. Since $B_m\to\infty$, positive weights occur at unbounded indices; by nesting and $L^2$-density of $\bigcup_m E_m$, \eqref{eq:mixture} shows that $\mu$ is atomless and has full $L^2$-support on $\mathcal A_\lambda(D)$. For $0<\eta<1$, let $J_\eta=\min\{j\ge1:q_j\le\eta\}$ and $A_\eta=E_{J_\eta}$. Then $A_\eta$ is compact, nowhere dense in $(\mathcal A_\lambda(D),L^2(\Omega))$ by part~(a), and satisfies $\mu(A_\eta)\ge1-q_{J_\eta}\ge1-\eta$. As in the proof of Theorem~\ref{thm:25}, $B_{J_\eta}\le B_1\eta^{-\kappa}$. Together with~\eqref{eq:dyadic-lip}, this gives $\|\gamma_1-\gamma_2\|_{L^\infty(\Omega)}\le B_1\eta^{-\kappa}\|\Lambda_{\gamma_1}-\Lambda_{\gamma_2}\|_*$ for $\gamma_1,\gamma_2\in A_\eta$. Since $\gamma_1-\gamma_2$ vanishes outside $D$, we have $\|\gamma_1-\gamma_2\|_{L^2(\Omega)}\le|D|^{1/2}\|\gamma_1-\gamma_2\|_{L^\infty(\Omega)}$, and the asserted estimate follows with $C_0=|D|^{1/2}B_1$.
\end{proof}

For Remark~\ref{rem:calderon-linfty-3d} in dimension $d\ge3$, Lemmas~\ref{lem:linfty-cont} and~\ref{lem:linfty-disc} apply without change, the dyadic-cube models $E_m$ ($N_m=2^{dm}$) remain nested, compact, and $L^2$-dense in $\mathcal A_\lambda(D)$, and~\eqref{eq:dyadic-lip} holds on each $E_m$ by~\cite{AlessandriniVessella2005,BerettaFrancini2011,Harrach2019}. The tail calculation above does not invoke injectivity outside $\bigcup_{m\ge1}E_m$: it directly yields an atomless law $\mu$ with full $L^2$-support on $\mathcal A_\lambda(D)$, concentrated on $\bigcup_{m\ge1}E_m$ (on which~\eqref{eq:dyadic-lip} implies injectivity), with $\mu(E_{J_\eta})\ge1-\eta$ and Lipschitz constant in $L^\infty$ at most $B_1\eta^{-\kappa}$ on $E_{J_\eta}$.

\section*{Use of AI tools}
The problems studied in this paper were formulated by the authors. Claude (Anthropic), ChatGPT (OpenAI), and Gemini (Google) were used to assist in drafting the manuscript and the proofs. Access to Claude was provided through Anthropic's Claude Team plan for scientists, and access to ChatGPT through ChatGPT for Academic Researchers. All results were verified by the authors, who take full responsibility for the content of the paper.

\section*{Acknowledgements}
The research was supported in part by the MIUR Excellence Department Project awarded to Dipartimento di Matematica, Università di Genova, CUP D33C23001110001. The authors are members of the ``Gruppo Nazionale per l’Analisi Matematica, la Probabilità e le loro Applicazioni'', of the ``Istituto Nazionale di Alta Matematica''.

{\small
\bibliographystyle{plain}
\bibliography{references_v14}

@article{AbrahamNickl2019,
  author  = {Abraham, Kweku and Nickl, Richard},
  title   = {On statistical {C}alder{\'o}n problems},
  journal = {Math. Stat. Learn.},
  volume  = {2},
  number  = {2},
  pages   = {165--216},
  year    = {2019}
}

@book{Grenander1981,
  author    = {Grenander, Ulf},
  title     = {Abstract Inference},
  publisher = {John Wiley \& Sons},
  address   = {New York},
  year      = {1981}
}

@article{GemanHwang1982,
  author  = {Geman, Stuart and Hwang, Chii-Ruey},
  title   = {Nonparametric maximum likelihood estimation by the method of sieves},
  journal = {The Annals of Statistics},
  volume  = {10},
  number  = {2},
  pages   = {401--414},
  year    = {1982},
  doi     = {10.1214/aos/1176345782}
}

@article{AlbertiArroyoSantacesaria2023,
  author  = {Alberti, Giovanni S. and Arroyo, {\'A}ngel and Santacesaria, Matteo},
  title   = {Inverse problems on low-dimensional manifolds},
  journal = {Nonlinearity},
  volume  = {36},
  number  = {1},
  pages   = {734--808},
  year    = {2023}
}

@article{AlbertiCapdeboscqPrivat2020,
  author  = {Alberti, Giovanni S. and Capdeboscq, Yves and Privat, Yannick},
  title   = {On the randomised stability constant for inverse problems},
  journal = {Math. Eng.},
  volume  = {2},
  number  = {2},
  pages   = {264--286},
  year    = {2020}
}

@misc{AlbertiPolettiSannaSantacesaria2026,
  author       = {Alberti, Giovanni S. and Poletti, Damiano and Sanna, Simone and Santacesaria, Matteo},
  title        = {Analytic inverse problems with finitely many random measurements},
  howpublished = {Preprint, arXiv:2608.14324},
  year         = {2026}
}

@misc{AlbertiSannaSantacesaria2026,
  author       = {Alberti, Giovanni S. and Sanna, Simone and Santacesaria, Matteo},
  title        = {Inverse problems with a single random measurement},
  howpublished = {Preprint, arXiv:2612.13517},
  year         = {2026}
}

@article{AlbertiSantacesaria2019,
  author  = {Alberti, Giovanni S. and Santacesaria, Matteo},
  title   = {{C}alder{\'o}n's inverse problem with a finite number of measurements},
  journal = {Forum Math. Sigma},
  volume  = {7},
  pages   = {e35},
  year    = {2019}
}

@article{AlbertiSantacesaria2021,
  author  = {Alberti, Giovanni S. and Santacesaria, Matteo},
  title   = {Infinite dimensional compressed sensing from anisotropic measurements and applications to inverse problems in {PDE}},
  journal = {Appl. Comput. Harmon. Anal.},
  volume  = {50},
  pages   = {105--146},
  year    = {2021}
}

@article{AlbertiSantacesaria2022,
  author  = {Alberti, Giovanni S. and Santacesaria, Matteo},
  title   = {Infinite-dimensional inverse problems with finite measurements},
  journal = {Arch. Ration. Mech. Anal.},
  volume  = {243},
  number  = {1},
  pages   = {1--31},
  year    = {2022}
}

@article{Alessandrini1988,
  author  = {Alessandrini, Giovanni},
  title   = {Stable determination of conductivity by boundary measurements},
  journal = {Appl. Anal.},
  volume  = {27},
  number  = {1-3},
  pages   = {153--172},
  year    = {1988}
}

@article{AlessandriniVessella2005,
  author  = {Alessandrini, Giovanni and Vessella, Sergio},
  title   = {{L}ipschitz stability for the inverse conductivity problem},
  journal = {Adv. in Appl. Math.},
  volume  = {35},
  number  = {2},
  pages   = {207--241},
  year    = {2005}
}

@article{Antun2020,
  author  = {Antun, Vegard and Renna, Francesco and Poon, Clarice and Adcock, Ben and Hansen, Anders C.},
  title   = {On instabilities of deep learning in image reconstruction and the potential costs of {AI}},
  journal = {Proc. Natl. Acad. Sci. USA},
  volume  = {117},
  number  = {48},
  pages   = {30088--30095},
  year    = {2020}
}

@article{ArbelGayraudRousseau2013,
  author  = {Arbel, Julyan and Gayraud, Ghislaine and Rousseau, Judith},
  title   = {{B}ayesian optimal adaptive estimation using a sieve prior},
  journal = {Scand. J. Stat.},
  volume  = {40},
  number  = {3},
  pages   = {549--570},
  year    = {2013}
}

@article{Arridge2019,
  author  = {Arridge, Simon and Maass, Peter and {\"O}ktem, Ozan and Sch{\"o}nlieb, Carola-Bibiane},
  title   = {Solving inverse problems using data-driven models},
  journal = {Acta Numer.},
  volume  = {28},
  pages   = {1--174},
  year    = {2019}
}

@article{AspriBerettaFranciniVessella2022,
  author  = {Aspri, Andrea and Beretta, Elena and Francini, Elisa and Vessella, Sergio},
  title   = {{L}ipschitz stable determination of polyhedral conductivity inclusions from local boundary measurements},
  journal = {SIAM J. Math. Anal.},
  volume  = {54},
  number  = {5},
  pages   = {5182--5222},
  year    = {2022}
}

@article{AstalaPaivarinta2006,
  author  = {Astala, Kari and P{\"a}iv{\"a}rinta, Lassi},
  title   = {{C}alder{\'o}n's inverse conductivity problem in the plane},
  journal = {Ann. of Math. (2)},
  volume  = {163},
  number  = {1},
  pages   = {265--299},
  year    = {2006}
}

@article{BaranskiGutmanSpiewak2020,
  author  = {Bara{\'n}ski, Krzysztof and Gutman, Yonatan and {\'S}piewak, Adam},
  title   = {A probabilistic {T}akens theorem},
  journal = {Nonlinearity},
  volume  = {33},
  number  = {9},
  pages   = {4940--4966},
  year    = {2020}
}

@article{BaranskiGutmanSpiewak2026,
  author  = {Bara{\'n}ski, Krzysztof and Gutman, Yonatan and {\'S}piewak, Adam},
  title   = {Regularity of almost-surely injective projections in {E}uclidean spaces},
  journal = {Ann. Sc. Norm. Super. Pisa Cl. Sci. (5)},
  volume  = {27},
  number  = {2},
  pages   = {1109--1144},
  year    = {2026}
}

@article{BarceloFaracoRuiz2007,
  author  = {Barcel{\'o}, Tom{\'a}s and Faraco, Daniel and Ruiz, Alberto},
  title   = {Stability of {C}alder{\'o}n inverse conductivity problem in the plane},
  journal = {J. Math. Pures Appl. (9)},
  volume  = {88},
  number  = {6},
  pages   = {522--556},
  year    = {2007}
}

@article{BerettaFrancini2011,
  author  = {Beretta, Elena and Francini, Elisa},
  title   = {{L}ipschitz stability for the electrical impedance tomography problem: the complex case},
  journal = {Comm. Partial Differential Equations},
  volume  = {36},
  number  = {10},
  pages   = {1723--1749},
  year    = {2011}
}

@article{BerettaFranciniVessella2021,
  author  = {Beretta, Elena and Francini, Elisa and Vessella, Sergio},
  title   = {{L}ipschitz stable determination of polygonal conductivity inclusions in a two-dimensional layered medium from the {D}irichlet-to-{N}eumann map},
  journal = {SIAM J. Math. Anal.},
  volume  = {53},
  number  = {4},
  pages   = {4303--4327},
  year    = {2021}
}

@book{Bogachev1998,
  author    = {Bogachev, Vladimir I.},
  title     = {Gaussian Measures},
  volume    = {62},
  series    = {Mathematical Surveys and Monographs},
  publisher = {American Mathematical Society},
  address   = {Providence, RI},
  year      = {1998}
}

@article{Bohr2023,
  author  = {Bohr, Jan},
  title   = {A {B}ernstein--von {M}ises theorem for the {C}alder{\'o}n problem with piecewise constant conductivities},
  journal = {Inverse Problems},
  volume  = {39},
  number  = {1},
  pages   = {015002},
  year    = {2023}
}

@article{Borcea2002,
  author  = {Borcea, Liliana},
  title   = {Electrical impedance tomography},
  journal = {Inverse Problems},
  volume  = {18},
  number  = {6},
  pages   = {R99--R136},
  year    = {2002}
}

@article{Bourgeois2013,
  author  = {Bourgeois, Laurent},
  title   = {A remark on {L}ipschitz stability for inverse problems},
  journal = {C. R. Math. Acad. Sci. Paris},
  volume  = {351},
  number  = {5-6},
  pages   = {187--190},
  year    = {2013}
}

@book{BurgisserCucker2013,
  author    = {B{\"u}rgisser, Peter and Cucker, Felipe},
  title     = {Condition: The Geometry of Numerical Algorithms},
  series    = {Grundlehren der mathematischen Wissenschaften},
  volume    = {349},
  publisher = {Springer},
  address   = {Heidelberg},
  year      = {2013}
}

@article{BurqTzvetkov2008,
  author  = {Burq, Nicolas and Tzvetkov, Nikolay},
  title   = {Random data {C}auchy theory for supercritical wave equations. {I}. {L}ocal theory},
  journal = {Invent. Math.},
  volume  = {173},
  number  = {3},
  pages   = {449--475},
  year    = {2008}
}

@incollection{Calderon1980,
  author    = {Calder{\'o}n, Alberto P.},
  title     = {On an inverse boundary value problem},
  booktitle = {Seminar on Numerical Analysis and its Applications to Continuum Physics (Rio de Janeiro, 1980)},
  pages     = {65--73},
  publisher = {Soc. Brasil. Mat.},
  address   = {Rio de Janeiro},
  year      = {1980}
}

@article{ClopFaracoRuiz2010,
  author  = {Clop, Albert and Faraco, Daniel and Ruiz, Alberto},
  title   = {Stability of {C}alder{\'o}n's inverse conductivity problem in the plane for discontinuous conductivities},
  journal = {Inverse Probl. Imaging},
  volume  = {4},
  number  = {1},
  pages   = {49--91},
  year    = {2010}
}

@article{CrippaDeLellis2008,
  author  = {Crippa, Gianluca and De Lellis, Camillo},
  title   = {Estimates and regularity results for the {D}i{P}erna--{L}ions flow},
  journal = {J. Reine Angew. Math.},
  volume  = {616},
  pages   = {15--46},
  year    = {2008}
}

@article{DeHoopEtAl2023,
  author  = {de Hoop, Maarten V. and Furuya, Takashi and Lin, Ching-Lung and Nakamura, Gen and Vashisth, Manmohan},
  title   = {Local recovery of a piecewise constant anisotropic conductivity in {EIT} on domains with exposed corners},
  journal = {Inverse Problems},
  volume  = {39},
  number  = {2},
  pages   = {025005},
  year    = {2023}
}

@misc{DeHoopKovachkiLassasNelsen2025,
  author       = {de Hoop, Maarten V. and Kovachki, Nikola B. and Lassas, Matti and Nelsen, Nicholas H.},
  title        = {Extension and neural operator approximation of the electrical impedance tomography inverse map},
  howpublished = {Preprint, arXiv:2511.20361},
  year         = {2025}
}

@article{DeHoopQiuScherzer2012,
  author  = {de Hoop, Maarten V. and Qiu, Lingyun and Scherzer, Otmar},
  title   = {Local analysis of inverse problems: {H}{\"o}lder stability and iterative reconstruction},
  journal = {Inverse Problems},
  volume  = {28},
  number  = {4},
  pages   = {045001},
  year    = {2012}
}

@article{DiCristoRondi2003,
  author  = {Di Cristo, Michele and Rondi, Luca},
  title   = {Examples of exponential instability for inverse inclusion and scattering problems},
  journal = {Inverse Problems},
  volume  = {19},
  number  = {3},
  pages   = {685--701},
  year    = {2003}
}

@article{DunlopStuart2016,
  author  = {Dunlop, Matthew M. and Stuart, Andrew M.},
  title   = {The {B}ayesian formulation of {EIT}: analysis and algorithms},
  journal = {Inverse Probl. Imaging},
  volume  = {10},
  number  = {4},
  pages   = {1007--1036},
  year    = {2016}
}

@book{EnglHankeNeubauer1996,
  author    = {Engl, Heinz W. and Hanke, Martin and Neubauer, Andreas},
  title     = {Regularization of Inverse Problems},
  volume    = {375},
  series    = {Mathematics and its Applications},
  publisher = {Kluwer Academic Publishers},
  address   = {Dordrecht},
  year      = {1996}
}

@article{EttingerSarigYomdin2008,
  author  = {Ettinger, Boris and Sarig, Niv and Yomdin, Yosef},
  title   = {Linear versus non-linear acquisition of step-functions},
  journal = {J. Geom. Anal.},
  volume  = {18},
  number  = {2},
  pages   = {369--399},
  year    = {2008}
}

@article{FaracoPrats2018,
  author  = {Faraco, Daniel and Prats, Mart{\'\i}},
  title   = {Characterization for stability in planar conductivities},
  journal = {J. Differential Equations},
  volume  = {264},
  number  = {9},
  pages   = {5659--5712},
  year    = {2018}
}

@book{Federer1969,
  author    = {Federer, Herbert},
  title     = {Geometric Measure Theory},
  series    = {Die Grundlehren der mathematischen Wissenschaften},
  volume    = {153},
  publisher = {Springer-Verlag},
  address   = {New York},
  year      = {1969}
}

@article{FuruyaKowWang2026,
  author  = {Furuya, Takashi and Kow, Pu-Zhao and Wang, Jenn-Nan},
  title   = {Consistency of the {B}ayes method for the inverse scattering problem with randomly truncated sieve priors},
  journal = {Inverse Probl. Imaging},
  volume  = {21},
  pages   = {222--244},
  year    = {2026}
}

@article{GardeHirvensaloHyvonen2026,
  author  = {Garde, Henrik and Hirvensalo, Markus and Hyv{\"o}nen, Nuutti},
  title   = {Infinite-dimensional {L}ipschitz stability in the {C}alder{\'o}n problem and general {Z}ernike bases},
  journal = {Calc. Var. Partial Differential Equations},
  volume  = {65},
  number  = {3},
  pages   = {Paper No. 89},
  year    = {2026}
}

@book{Giaquinta1983,
  author    = {Giaquinta, Mariano},
  title     = {Multiple Integrals in the Calculus of Variations and Nonlinear Elliptic Systems},
  volume    = {105},
  series    = {Annals of Mathematics Studies},
  publisher = {Princeton University Press},
  address   = {Princeton, NJ},
  year      = {1983}
}

@book{GilbargTrudinger2001,
  author    = {Gilbarg, David and Trudinger, Neil S.},
  title     = {Elliptic Partial Differential Equations of Second Order},
  series    = {Classics in Mathematics},
  publisher = {Springer-Verlag},
  address   = {Berlin},
  year      = {2001},
  note      = {Reprint of the 1998 edition}
}

@article{GiordanoNickl2020,
  author  = {Giordano, Matteo and Nickl, Richard},
  title   = {Consistency of {B}ayesian inference with {G}aussian process priors in an elliptic inverse problem},
  journal = {Inverse Problems},
  volume  = {36},
  number  = {8},
  pages   = {085001},
  year    = {2020}
}

@article{Harrach2019,
  author  = {Harrach, Bastian},
  title   = {Uniqueness and {L}ipschitz stability in electrical impedance tomography with finitely many electrodes},
  journal = {Inverse Problems},
  volume  = {35},
  number  = {2},
  pages   = {024005},
  year    = {2019}
}

@article{IsaevNovikov2012,
  author  = {Isaev, Mikhail I. and Novikov, Roman G.},
  title   = {Energy and regularity dependent stability estimates for the {G}el'fand inverse problem in multidimensions},
  journal = {J. Inverse Ill-Posed Probl.},
  volume  = {20},
  number  = {3},
  pages   = {313--325},
  year    = {2012}
}

@article{Isakov2011,
  author  = {Isakov, Victor},
  title   = {Increasing stability for the {S}chr{\"o}dinger potential from the {D}irichlet-to-{N}eumann map},
  journal = {Discrete Contin. Dyn. Syst. Ser. S},
  volume  = {4},
  number  = {3},
  pages   = {631--640},
  year    = {2011}
}

@book{Isakov2017,
  author    = {Isakov, Victor},
  title     = {Inverse Problems for Partial Differential Equations},
  volume    = {127},
  series    = {Applied Mathematical Sciences},
  publisher = {Springer},
  address   = {Cham},
  edition   = {third},
  year      = {2017}
}

@book{Kechris1995,
  author    = {Kechris, Alexander S.},
  title     = {Classical Descriptive Set Theory},
  volume    = {156},
  series    = {Graduate Texts in Mathematics},
  publisher = {Springer-Verlag},
  address   = {New York},
  year      = {1995}
}

@article{KekkonenLassasSaksmanSiltanen2023,
  author  = {Kekkonen, Hanne and Lassas, Matti and Saksman, Eero and Siltanen, Samuli},
  title   = {Random tree {B}esov priors -- towards fractal imaging},
  journal = {Inverse Probl. Imaging},
  volume  = {17},
  number  = {2},
  pages   = {507--531},
  year    = {2023}
}

@article{KnapikSalomond2018,
  author  = {Knapik, Bartek and Salomond, Jean-Bernard},
  title   = {A general approach to posterior contraction in nonparametric inverse problems},
  journal = {Bernoulli},
  volume  = {24},
  number  = {3},
  pages   = {2091--2121},
  year    = {2018}
}

@article{KochRulandSalo2021,
  author  = {Koch, Herbert and R{\"u}land, Angkana and Salo, Mikko},
  title   = {On instability mechanisms for inverse problems},
  journal = {Ars Inven. Anal.},
  year    = {2021},
  note    = {Paper No. 7, 93 pp.}
}

@article{KonRitterWerschulz1991,
  author  = {Kon, Mark A. and Ritter, Klaus and Werschulz, Arthur G.},
  title   = {On the average case solvability of ill-posed problems},
  journal = {J. Complexity},
  volume  = {7},
  number  = {3},
  pages   = {220--224},
  year    = {1991}
}

@article{LassasPaivarintaSaksman2008,
  author  = {Lassas, Matti and P{\"a}iv{\"a}rinta, Lassi and Saksman, Eero},
  title   = {Inverse scattering problem for a two dimensional random potential},
  journal = {Comm. Math. Phys.},
  volume  = {279},
  number  = {3},
  pages   = {669--703},
  year    = {2008}
}

@article{LassasSaksmanSiltanen2009,
  author  = {Lassas, Matti and Saksman, Eero and Siltanen, Samuli},
  title   = {Discretization-invariant {B}ayesian inversion and {B}esov space priors},
  journal = {Inverse Probl. Imaging},
  volume  = {3},
  number  = {1},
  pages   = {87--122},
  year    = {2009}
}

@misc{LiOpreaWangYang2024,
  author       = {Li, Qin and Oprea, Maria and Wang, Li and Yang, Yunan},
  title        = {Stochastic inverse problem: stability, regularization and {W}asserstein gradient flow},
  howpublished = {Preprint, arXiv:2410.00229},
  year         = {2024}
}

@article{LiVogelius2000,
  author  = {Li, Yan Yan and Vogelius, Michael},
  title   = {Gradient estimates for solutions to divergence form elliptic equations with discontinuous coefficients},
  journal = {Arch. Ration. Mech. Anal.},
  volume  = {153},
  number  = {2},
  pages   = {91--151},
  year    = {2000}
}

@article{Maiorov1994,
  author  = {Maiorov, Vitaly E.},
  title   = {{K}olmogorov's {$(n,\delta)$}-widths of spaces of smooth functions},
  journal = {Russian Acad. Sci. Sb. Math.},
  volume  = {79},
  number  = {2},
  pages   = {265--279},
  year    = {1994},
  note    = {Translation of Mat. Sb. 184 (1993), no. 7, 49--70}
}

@article{Mandache2001,
  author  = {Mandache, Niculae},
  title   = {Exponential instability in an inverse problem for the {S}chr{\"o}dinger equation},
  journal = {Inverse Problems},
  volume  = {17},
  number  = {5},
  pages   = {1435--1444},
  year    = {2001}
}

@article{MarczewskiSikorski1949,
  author  = {Marczewski, Edward and Sikorski, Roman},
  title   = {Remarks on measure and category},
  journal = {Colloq. Math.},
  volume  = {2},
  pages   = {13--19},
  year    = {1949}
}

@article{Meyers1963,
  author  = {Meyers, Norman G.},
  title   = {An {$L^p$}-estimate for the gradient of solutions of second order elliptic divergence equations},
  journal = {Ann. Scuola Norm. Sup. Pisa Cl. Sci. (3)},
  volume  = {17},
  number  = {3},
  pages   = {189--206},
  year    = {1963}
}

@book{MuellerSiltanen2012,
  author    = {Mueller, Jennifer L. and Siltanen, Samuli},
  title     = {Linear and Nonlinear Inverse Problems with Practical Applications},
  volume    = {10},
  series    = {Computational Science \& Engineering},
  publisher = {SIAM},
  address   = {Philadelphia, PA},
  year      = {2012}
}

@article{Nachman1996,
  author  = {Nachman, Adrian I.},
  title   = {Global uniqueness for a two-dimensional inverse boundary value problem},
  journal = {Ann. of Math. (2)},
  volume  = {143},
  number  = {1},
  pages   = {71--96},
  year    = {1996}
}

@misc{NelsenYang2025,
  author       = {Nelsen, Nicholas H. and Yang, Yunan},
  title        = {Operator learning meets inverse problems: a probabilistic perspective},
  howpublished = {Preprint, arXiv:2508.20207},
  year         = {2025}
}

@book{Nickl2023,
  author    = {Nickl, Richard},
  title     = {Bayesian Non-linear Statistical Inverse Problems},
  series    = {Zurich Lectures in Advanced Mathematics},
  publisher = {EMS Press},
  address   = {Berlin},
  year      = {2023}
}

@book{NovakWozniakowski2008,
  author    = {Novak, Erich and Wo{\'z}niakowski, Henryk},
  title     = {Tractability of Multivariate Problems. {V}ol. {I}: Linear Information},
  volume    = {6},
  series    = {EMS Tracts in Mathematics},
  publisher = {European Mathematical Society (EMS)},
  address   = {Z{\"u}rich},
  year      = {2008}
}

@article{Novikov2011,
  author  = {Novikov, Roman G.},
  title   = {New global stability estimates for the {G}el'fand--{C}alder{\'o}n inverse problem},
  journal = {Inverse Problems},
  volume  = {27},
  number  = {1},
  pages   = {015001},
  year    = {2011}
}

@misc{OpenAI2026,
  author       = {{OpenAI}},
  title        = {Nonuniqueness for bounded measurable scalar conductivities in three dimensions},
  howpublished = {Preprint, \url{https://github.com/openai/math}},
  year         = {2026}
}

@book{Oxtoby1980,
  author    = {Oxtoby, John C.},
  title     = {Measure and Category},
  edition   = {second},
  series    = {Graduate Texts in Mathematics},
  volume    = {2},
  publisher = {Springer-Verlag},
  address   = {New York},
  year      = {1980}
}

@article{Ray2013,
  author  = {Ray, Kolyan},
  title   = {{B}ayesian inverse problems with non-conjugate priors},
  journal = {Electron. J. Stat.},
  volume  = {7},
  pages   = {2516--2549},
  year    = {2013}
}

@article{Rondi2006,
  author  = {Rondi, Luca},
  title   = {A remark on a paper by {A}lessandrini and {V}essella},
  journal = {Adv. in Appl. Math.},
  volume  = {36},
  number  = {1},
  pages   = {67--69},
  year    = {2006}
}

@article{Santacesaria2013,
  author  = {Santacesaria, Matteo},
  title   = {New global stability estimates for the {C}alder{\'o}n problem in two dimensions},
  journal = {J. Inst. Math. Jussieu},
  volume  = {12},
  number  = {3},
  pages   = {553--569},
  year    = {2013}
}

@article{Santacesaria2015,
  author  = {Santacesaria, Matteo},
  title   = {A {H}{\"o}lder-logarithmic stability estimate for an inverse problem in two dimensions},
  journal = {J. Inverse Ill-Posed Probl.},
  volume  = {23},
  number  = {1},
  pages   = {51--73},
  year    = {2015}
}

@misc{SarieddineJimenez2026,
  author       = {Sarieddine, Leonid and Jimenez, Raul},
  title        = {Singular value counts and metric entropy in {C}alder{\'o}n's inverse conductivity problem},
  howpublished = {Preprint, arXiv:2611.37652},
  year         = {2026}
}

@article{Sprungk2020,
  author  = {Sprungk, Bj{\"o}rn},
  title   = {On the local {L}ipschitz stability of {B}ayesian inverse problems},
  journal = {Inverse Problems},
  volume  = {36},
  number  = {5},
  pages   = {055015},
  year    = {2020}
}

@article{Stuart2010,
  author  = {Stuart, Andrew M.},
  title   = {Inverse problems: a {B}ayesian perspective},
  journal = {Acta Numer.},
  volume  = {19},
  pages   = {451--559},
  year    = {2010}
}

@article{SylvesterUhlmann1987,
  author  = {Sylvester, John and Uhlmann, Gunther},
  title   = {A global uniqueness theorem for an inverse boundary value problem},
  journal = {Ann. of Math. (2)},
  volume  = {125},
  number  = {1},
  pages   = {153--169},
  year    = {1987}
}

@article{SylvesterUhlmann1988,
  author  = {Sylvester, John and Uhlmann, Gunther},
  title   = {Inverse boundary value problems at the boundary: continuous dependence},
  journal = {Comm. Pure Appl. Math.},
  volume  = {41},
  number  = {2},
  pages   = {197--219},
  year    = {1988}
}

@book{TikhonovArsenin1977,
  author    = {Tikhonov, Andrey N. and Arsenin, Vasiliy Y.},
  title     = {Solutions of Ill-Posed Problems},
  publisher = {V. H. Winston \& Sons},
  address   = {Washington, D.C.},
  year      = {1977}
}

@article{Uhlmann2009,
  author  = {Uhlmann, Gunther},
  title   = {Electrical impedance tomography and {C}alder{\'o}n's problem},
  journal = {Inverse Problems},
  volume  = {25},
  number  = {12},
  pages   = {123011},
  year    = {2009}
}

@article{Wozniakowski1986,
  author  = {Wo{\'z}niakowski, Henryk},
  title   = {Probabilistic setting of information-based complexity},
  journal = {J. Complexity},
  volume  = {2},
  number  = {3},
  pages   = {255--269},
  year    = {1986}
}

@article{WuVerdu2010,
  author  = {Wu, Yihong and Verd{\'u}, Sergio},
  title   = {{R}{\'e}nyi information dimension: fundamental limits of almost lossless analog compression},
  journal = {IEEE Trans. Inform. Theory},
  volume  = {56},
  number  = {8},
  pages   = {3721--3748},
  year    = {2010}
}
}

\end{document}